\documentclass[reqno]{amsart}
\usepackage[english]{babel}
\usepackage{csquotes}
\usepackage[letterpaper,top=2cm,bottom=2cm,left=3cm,right=3cm,marginparwidth=1.75cm]{geometry}
\usepackage{tikz}
\usepackage{enumitem}
\usepackage[maxbibnames=99,backend=biber,url=false,style=alphabetic,doi=true,eprint=true]{biblatex}
\DeclareFieldFormat[article,incollection,inproceedings,unpublished]{title}{\mkbibemph{#1}}
\DeclareFieldFormat{journaltitle}{#1\isdot}
\DeclareFieldFormat[article]{pages}{#1}
\renewbibmacro*{url+urldate}{%
}
\AtEveryBibitem{
\clearfield{isbn}
\clearfield{issn}
\clearlist{location}
\clearfield{month}
\clearfield{day}
\clearlist{language}
\clearlist{translator}
\clearfield{urldate}
\clearfield{pubstate}
\clearfield{url}
\renewbibmacro{in:}{}
}
\defbibheading{bibliography}[\refname]{\section*{#1}}

\usepackage{amsmath,amsfonts,amssymb,xcolor,dsfont,mathtools}
\usepackage[colorlinks=true,allcolors=black]{hyperref}
\usepackage{zref-clever}
\IfFormatAtLeastTF{2026-06-01}{}{\usepackage{aliascnt}}

\zcsetup{countertype={subsection=subsection}}
\zcLanguageSetup{english}{cap}
\zcRefTypeSetup{section}{cap=false}
\zcRefTypeSetup{subsection}{
cap=false,
name-sg=subsection,
Name-sg=Subsection,
name-pl=subsections,
Name-pl=Subsections
}
\providecommand{\cref}[1]{\zcref{#1}}
\providecommand{\Cref}[1]{\zcref[S]{#1}}

\zcRefTypeSetup{item}{
name-sg=,
Name-sg=,
name-pl=,
Name-pl=,
refbounds={,(,),}
}
\zcRefTypeSetup{equation}{
name-sg=,
Name-sg=,
name-pl=,
Name-pl=,
rangesep={\textendash},
refbounds-first-rb={(,,,},
refbounds-mid-rb={(,,,},
refbounds-mid-re={,,,)},
refbounds-last-re={,,,)}
}

\NewDocumentCommand{\NewTheoremWithZref}{ m o m m }{%
\IfNoValueTF{#2}{%
\newtheorem{#1}{#3}%
\zcRefTypeSetup{#1}{%
name-sg=#3, Name-sg=#3, name-pl=#4, Name-pl=#4%
}%
}{%
\IfFormatAtLeastTF{2026-06-01}{%
\newtheorem{#1}[#2]{#3}%
}{%
\newaliascnt{#1}{#2}%
\newtheorem{#1}[#1]{#3}%
\aliascntresetthe{#1}%
}%
\zcRefTypeSetup{#1}{%
name-sg=#3, Name-sg=#3, name-pl=#4, Name-pl=#4%
}%
}%
}

\numberwithin{equation}{section}

\newtheoremstyle{kmintroplain}
{6pt}{6pt}{\itshape}{}{\bfseries}{.}{.5em}
{\thmname{#1}\thmnote{ (#3)}}
\theoremstyle{kmintroplain}
\newtheorem{kmmaintheorem}{Main Theorem}

\zcRefTypeSetup{kmmaintheorem}{
name-sg=main theorem,
Name-sg=Main Theorem,
name-pl=main theorems,
Name-pl=Main Theorems,
namesep={}
}
\newtheorem{kmintrocorollary}{Corollary}

\zcRefTypeSetup{kmintrocorollary}{
name-sg=corollary,
Name-sg=Corollary,
name-pl=corollaries,
Name-pl=Corollaries,
namesep={}
}
\theoremstyle{plain}

\zcRefTypeSetup{itheorem}{
name-sg=theorem,
Name-sg=Theorem,
name-pl=theorems,
Name-pl=Theorems
}
\newtheorem{theorem}{Theorem}[section]

\NewTheoremWithZref{corollary}[theorem]{Corollary}{Corollaries}
\NewTheoremWithZref{lemma}[theorem]{Lemma}{Lemmas}
\NewTheoremWithZref{proposition}[theorem]{Proposition}{Propositions}
\NewTheoremWithZref{definition}[theorem]{Definition}{Definitions}

\theoremstyle{remark}
\NewTheoremWithZref{remark}[theorem]{Remark}{Remarks}

\newcommand{\N}{\mathbb{N}}
\newcommand{\Z}{\mathbb{Z}}
\newcommand{\Q}{\mathbb{Q}}
\newcommand{\C}{\mathbb{C}}
\newcommand\bi{\text{\boldmath{$i$}}}
\newcommand\bj{\text{\boldmath{$j$}}}
\newcommand{\NH}{\mathrm{NH}}
\newcommand{\al}{\alpha}

\newcommand{\mmod}{\operatorname{-mod}}
\newcommand{\gmod}{\operatorname{-gmod}}
\newcommand{\ep}{\varepsilon}
\newcommand{\UU}{\mathfrak{U}}
\newcommand\kk{\Bbbk}
\renewcommand{\sl}{\mathfrak{sl}}
\newcommand{\selfext}{M}
\newcommand{\wts}{X}
\newcommand\one{\mathds{1}}

\newcommand\transpose{\textup{T}}
\newcommand\llbracket{[\![}
\newcommand\rrbracket{]\!]}
\DeclareMathOperator{\height}{ht}
\DeclareMathOperator{\head}{head}

\newcommand{\id}{\mathrm{id}}
\DeclareMathOperator{\wt}{wt}
\DeclareMathOperator{\Ext}{Ext}
\DeclareMathOperator{\Hom}{Hom}
\DeclareMathOperator{\End}{End}
\DeclareMathOperator{\defect}{def}

\DeclareMathOperator{\Lusz}{Lusz}

\usetikzlibrary{arrows.meta,calc}

\tikzset{
centerzero/.style={
>=To,
line cap=round, line join=round,
baseline={([yshift=-0.5ex]#1)},
},
centerzero/.default={0,0},
anchorbase/.style={centerzero=current bounding box.center},
}

\tikzset{KM/.style={thin,black}}

\tikzset{pinhead/.style={thin,gray,fill=yellow!40!white}}

\newcommand\dotlabel[1]{$\color{teal!75!black}\scriptstyle{#1}$}

\newcommand\regionlabel[1]{$\color{gray}\scriptstyle{#1}$}

\newcommand\strandlabel[1]{$\color{olive!75!black}\scriptstyle{#1}$}

\newcommand\strand[2]{\node at (#1) {\strandlabel{#2}}}

\newcommand\region[2]{\node at (#1) {\regionlabel{#2}}}

\newcommand\botlabel[1]{node[inner sep=0.5pt,anchor=north] {\strandlabel{#1}}}

\newcommand\toplabel[1]{node[anchor=south,inner sep=0.5pt] {\strandlabel{#1}}}

\newcommand\closeddot[2][black]{
\node at (#2) {\color{#1}$\scriptstyle{\bullet}$}
}

\newcommand\opendot[2][black]{
\node at (#2) {\color{white} $\scriptstyle{\bullet}$};\node at (#2) {\color{#1}$\scriptstyle{\circ}$}
}

\newcommand\multopendot[3]{
\opendot{#1};
\draw (#1) node[anchor=#2] {\dotlabel{#3}}
}

\newcommand\braidup{to[out=up,in=down]}

\newcommand{\pin}[3]{
\path (#1) node[inner sep=1.6pt] (x) {} to (#2) node[rectangle,rounded corners,draw,pinhead,inner sep=2.5pt](y) {$\color{black}\scriptstyle#3$};
\draw[Triangle Cap-,thick,gray] (x)--(y);
\closeddot{#1}
}

\newcommand{\pinpin}[4]{
\path (#1) node[inner sep=1.6pt] (x) {} to (#3) node[rectangle,rounded corners,draw,pinhead,inner sep=2.5pt](y) {$\color{black}\scriptstyle#4$};
\draw[Triangle Cap-,thick,gray] (x)--(#2)--(y);
\closeddot{#2}; \closeddot{#1}
}

\newcommand{\pinpinpin}[5]{
\path (#1) node[inner sep=1.6pt] (x) {} to (#4) node[rectangle,rounded corners,draw,pinhead,inner sep=2.5pt](y) {$\color{black}\scriptstyle#5$};
\draw[Triangle Cap-,thick,gray] (x)--(#2)--(#3)--(y);
\closeddot{#3}; \closeddot{#2}; \closeddot{#1}
}

\newcommand{\proofacwgen}[2]{%
\draw[to-] (#1)++(-0.25,0) arc(180:-180:0.25);
\strand{#1}{#2};
\node at ($(#1)+(.55,0)$) {$(u)$};
}

\newcommand{\proofbubble}[1]{\begin{tikzpicture}[KM,baseline=-1mm]
\draw[to-] (-0.25,0) arc(180:-180:0.25);
\strand{0,0}{#1};
\node at (.55,0) {$(u)$};
\end{tikzpicture}}

\title{Kleshchev--Martin conjecture for cyclotomic KLR algebras of affine type A}

\author{Jonathan Brundan}
\address[J.B.]{Department of Mathematics, University of Oregon, Eugene, OR, USA}
\urladdr{\href{https://pages.uoregon.edu/brundan}{https://pages.uoregon.edu/brundan}, \textrm{\textit{ORCID}:} \href{https://orcid.org/0009-0009-2793-216X}{0009-0009-2793-216X}}
\email{brundan@uoregon.edu}

\author{Alistair Savage}
\address[A.S.]{Department of Mathematics and Statistics, University of Ottawa, Ottawa, ON, Canada}
\urladdr{\href{https://alistairsavage.ca}{https://alistairsavage.ca}, \textrm{\textit{ORCID}:} \href{https://orcid.org/0000-0002-2859-0239}{0000-0002-2859-0239}}
\email{alistair.savage@uottawa.ca}

\author{Ben Webster}
\address[B.W.]{Department of Pure Mathematics, University of Waterloo \& Perimeter Institute for Theoretical Physics,
Waterloo, ON, Canada}
\urladdr{\href{https://bwebste.github.io}{https://bwebste.github.io}, \textrm{\textit{ORCID}:} \href{https://orcid.org/0000-0003-1896-5540}{0000-0003-1896-5540}}
\email{ben.webster@uwaterloo.ca}

\thanks{Research supported in part by NSF grant DMS-2348840 (J.B.), NSERC grant RGPIN-2023-03842 (A.S.) and NSERC grant RGPIN-2024-03760 (B.W.). Research at Perimeter Institute is supported in part by the Government of Canada through the Department of Innovation, Science and Economic Development and by the Province of Ontario through the Ministry of Colleges and Universities.}



\hypersetup{
pdftitle={Kleshchev--Martin conjecture for cyclotomic KLR algebras of affine type A},
pdfauthor={Jonathan Brundan, Alistair Savage and Ben Webster},
pdfkeywords={Self-extensions of irreducible modules, cyclotomic quiver Hecke algebras, Iwahori--Hecke algebras of type A, modular representations of symmetric groups, Kleshchev--Martin conjecture, Kac--Moody 2-categories}
}

\begin{document}

\begin{abstract}
We prove that irreducible modules over the cyclotomic KLR algebra $R_\beta^\Lambda$ of type $A^{(1)}_{e-1}$ have no self-extensions over any field provided that $e \geq 3$ and $\Lambda$ is a sum of distinct fundamental weights.  Our argument interprets a recent AI-assisted proof of the Kleshchev--Martin conjecture by Boehmler and Marczinzik in terms of bubble generating functions in the Kac--Moody 2-category. 
The Kleshchev--Martin conjecture for symmetric groups in odd characteristic and 
its analogue for Iwahori--Hecke algebras of type $A$
in quantum characteristic at least 3 follow from our result via the 
Brundan--Kleshchev isomorphism. 
\end{abstract}

\maketitle
\tableofcontents

\setcounter{section}{0}
\section{Introduction}
\label{sec:intro}

A conjecture formulated by Kleshchev and Martin in the late 1980s
asserts that
the group algebra $\kk S_n$ of the
symmetric group $S_n$ over a field $\kk$ of characteristic $p \neq 2$
has no self-extensions, that is,
$$
\Ext^1_{\kk S_n}(D,D)=0
$$
for all irreducible $\kk S_n$-modules $D$.
Early progress
was made by Kleshchev and Sheth
\cite[Th.~2.10]{kleshchevExtensionsSimple1999}, who proved
that $\Ext^1_{\kk S_n}(D,D)=0$
for irreducible modules $D$ indexed by $p$-regular partitions with at most $p-1$ non-zero parts.
This bound was extended to $p+2$ parts
in \cite[Th.~C]{geraniosSelfextensionsIrreducible2022};
the same paper also proved the conjecture for all irreducible modules in RoCK blocks \cite[Th.~A]{geraniosSelfextensionsIrreducible2022}
and in blocks of weight at most seven \cite[Th.~B]{geraniosSelfextensionsIrreducible2022}.
In their work, Geranios, Kleshchev and Morotti developed a strategy to approach the conjecture based on divided-power $i$-induction and $i$-restriction functors, reflections along $\sl_2$-strings in the underlying crystal, and the analysis of a minimal counterexample.
Morotti's subsequent paper \cite{morottiSelfextensionsIrreducible2025}
developed these ideas further, showing in particular that a minimal counterexample to the conjecture is labelled by a partition whose normal nodes all have the same residue.

A proof of the full conjecture was posted on Hexagon \cite{boehmlerSelfextensionsSimple2026} on December 13, 2026.  The authors of \cite{boehmlerSelfextensionsSimple2026} indicate that the text was generated largely by AI.
Their argument exploits the action of (central) symmetric polynomials in the Jucys--Murphy elements on a self-extension. Using this, they recover Morotti's result about a minimal counterexample and extract additional information which can be tracked under
$i$-induction functors via a calculation
involving certain rational functions $Q_n(u)$. We immediately recognized the latter as bubble generating functions in Khovanov's Heisenberg category \cite{Khovanov-2014}; for example, the recursion
\cite[Lem.~3.1]{boehmlerSelfextensionsSimple2026} is exactly the bubble slide relation from \cite[(3.18)]{brundanHeisenbergKacMoody2020}.
This observation suggested to us that the argument could be simplified further by rephrasing it in terms of KLR algebras,
using instead the bubble slide relation
\cite[(3.63)]{brundanHeisenbergKacMoody2020}
for the bubble generating functions in the Kac--Moody 2-category of Khovanov, Lauda and Rouquier \cite{KhovanovLauda-2010,Rou2KM}.

To state the main result of the paper,
let $\kk$ be an arbitrary field and $e\ge 2$.
Let $I\coloneq\Z/e\Z$, $Q_+\coloneq\bigoplus_{i \in I} \N \alpha_i$ be the positive cone in the root lattice of type $A^{(1)}_{e-1}$,
and $\Lambda$ be a dominant weight,
so $h_i(\Lambda) \in \N$ for all simple coroots
$h_i\:(i\in I)$. We assume that
the level $\ell \coloneq \sum_{i \in I} h_i(\Lambda)$ is non-zero.
The most important special case is when $\Lambda$ is one of the fundamental weights $\Lambda_i\ (i \in I)$.
For $\beta\in Q_+$, let $R_\beta^{\Lambda}$ be the corresponding cyclotomic
KLR algebra of type $A^{(1)}_{e-1}$ over $\kk$, which is defined precisely in \cref{sec:KLR}.

\begin{kmmaintheorem}\label{thm:main}
Assuming that $e \geq 3$ and 
$h_i(\Lambda)\leq 1$ for all $i \in I$,
the cyclotomic KLR algebra $R \coloneq R^{\Lambda}_\beta$
has no self-extensions, that is,
$\Ext_R^1(D,D)=0$
for all irreducible $R$-modules $D$.
\end{kmmaintheorem}

Our proof of this is analogous to the argument of \cite{boehmlerSelfextensionsSimple2026}, but we carry out the two main calculations required
using standard relations in the Kac--Moody 2-category.
We also extend their argument to more general $\Lambda$ by applying induction on the defect of the block containing a hypothetical counterexample, rather than on the height of $\beta$ alone.
In the statement of the Main Theorem,
there is no restriction on the characteristic of $\kk$; in particular,
it holds over fields of characteristic two.

In fact,
the conditions $e \geq 3$ and
$h_i(\Lambda) \leq 1$ for all $i \in I$ in the Main Theorem
are necessary as well as sufficient for
the algebras $R^\Lambda_\beta$ to have no self-extensions for all $\beta \in Q_+$.
Necessity is easy to prove.
Indeed, if $e=2$, the defining relations
of the cyclotomic KLR algebra give
\[
R_{\alpha_i+\alpha_{i+1}}^{\Lambda_i}\cong\kk[x]/(x^2),
\]
whose irreducible module has a non-split self-extension. 
For any $\Lambda$ and $i\in I$ with $h_i(\Lambda)\geq 1$,
the algebra
$R_{\alpha_i+\alpha_{i+1}}^{\Lambda_i}$
is a quotient of $R_{\alpha_i+\alpha_{i+1}}^\Lambda$, so this proves that $R^\Lambda_{\alpha_i+\alpha_{i+1}}$
has self-extensions when $e=2$.
Also, for any $e$ and $i\in I$,
$$
R^\Lambda_{\alpha_i}\cong \kk[x] / \big(x^{h_i(\Lambda)}\big),
$$
which has self-extensions when
$h_i(\Lambda) \geq 2$.

Now let $H_n$ be the
Iwahori--Hecke algebra of type $A$ over a field $\kk$,
with generators satisfying the quadratic
relation $(T_i-\xi)(T_i+1)=0$ for
$\xi\in \kk^\times$.
Let $e$ be the {\em quantum characteristic}, that is, the least positive integer
such that $1+\xi+\cdots+\xi^{e-1}=0$, or $\infty$ if no
such integer exists.

\begin{kmintrocorollary}\label{thm:hecke}
Assuming that $e \geq 3$, the Iwahori--Hecke algebra $H_n$ has no self-extensions.
In particular, taking $\xi=1$ so that
$H_n \cong \kk S_n$,
the group algebra $\kk S_n$ has no self-extensions whenever  $\operatorname{char}\kk\ne2$.
\end{kmintrocorollary}

\begin{proof}
If $e = \infty$ then $H_n$ is semisimple
\cite[Th.~4.3]{dipperBlocksIdempotents1987}, so the assertion follows immediately.
If $3 \leq e < \infty$
then the isomorphism theorem of \cite{BKKL} implies that
\[
H_n \cong
\bigoplus_{\substack{\beta\in Q_+\\\operatorname{ht}(\beta)=n}}
R_\beta^{\Lambda_0},
\]
and the assertion follows from the Main Theorem with $\Lambda=\Lambda_0$.
\end{proof}

We now describe the proof in more detail.
Suppose that $\beta=\sum_{i\in I} m_i\alpha_i$ and let $n\coloneq \sum_{i \in I} m_i$ be its height.
The algebra $R = R^{\Lambda}_{\beta}$
carries a natural $\Z$-grading. As with any finite-dimensional graded algebra, any irreducible $R$-module $D$ is gradable, that is, it can be equipped with a $\Z$-grading, and this grading is unique up to isomorphism and grading shift. A choice of grading on $D$
induces a grading
$$
\Ext^1_R(D,D) = \bigoplus_{d \in \Z} \Ext^1_R(D,D)_d.
$$
By a straightforward parity argument,
$\Ext^1_R(D,D)_d = 0$ unless $d$ is even; see \cref{lem:parity}.
Thus it suffices to show that every graded extension
\begin{equation}\label{eq:extension}
0\longrightarrow q^{2d}D\stackrel{\iota}{\longrightarrow} \selfext\stackrel{\pi}{\longrightarrow} D
\longrightarrow 0
\end{equation}
for $d \in \Z$ 
and degree-preserving homomorphisms $\iota$, $\pi$ splits.
Here, $q$ is the upward grading shift functor.

Suppose that $D$ gives a counterexample to this statement.  We can then fix a choice of a non-split short exact sequence of the form \cref{eq:extension}.
Let $\nu\colon \selfext\rightarrow \selfext$
be the composition of $\pi\colon \selfext \rightarrow D$,
the isomorphism
$D \xrightarrow{\sim} q^{2d} D$ of degree $2d$ defined by the identity map, and then $\iota\colon q^{2d}D \rightarrow \selfext$.
The module $D$ is absolutely irreducible
by \cite[Cor.~3.19]{KLI} and any central element of $R$ of positive degree annihilates $D$. It follows that a positive-degree central element acts on $\selfext$ as
a scalar multiple of $\nu$.
For each $i \in I$,
consider the generating function
\[
z_i(u) = \sum_{k=0}^{m_i} (-1)^k z_{i,k} u^{m_i-k} \in Z(R)[u],
\]
where $z_{i,k}$
is the sum over all string labellings of the elementary symmetric polynomials
of degree $k$ in dots on the $i$-strings in the labelling; see \cref{zidef}.
For $1 \leq k \leq m_i$, the central element $z_{i,k}$ has
degree $2k$, so it acts by zero on $\selfext$ unless $k=d$.
Hence,
there is a unique scalar $c_i(\selfext)$ such that
$z_i(u)$ acts on $\selfext$ by $u^{m_i} \, \id_\selfext + c_i(\selfext) u^{m_i-d} \nu$.
For comparison, in the symmetric group case in odd characteristic, the rational function $c_\selfext(u)$ in \cite[(8)]{boehmlerSelfextensionsSimple2026} is related to our scalars $c_i(\selfext)$ by
$c_\selfext(u) = (-1)^d\sum_{i \in I} \frac{c_i(\selfext)}{(u-i)^d}$.
Thus, the grading ensures that every pole of $c_\selfext(u)$ has order $d$.

Letting $r \coloneq\ep_i(D) = \max\{k \geq 0\:|\:E_i^k D \neq 0\}$, it is well known that
the divided-power $i$-restriction functor $E_i^{(r)}$ maps $D$ to an irreducible module;
see, e.g., \cite[Lem.~3.8]{KLI}. We say that
$i$ is a {\em splitting index} for \cref{eq:extension}
if $r > 0$ and the image of the extension under the exact functor $E_i^{(r)}$ is a split extension.
The key assertion about splitting indices, proved in \cref{prop:splitting} as the KLR analogue of \cite[Prop.~2.1]{boehmlerSelfextensionsSimple2026},
is as follows:
\begin{center}
\fbox{
\begin{minipage}{0.65\textwidth}
If $i$ is a splitting index
then $c_i(\selfext) \neq 0$ and $c_{j}(\selfext) = 0$ for all $j \neq i$.
\end{minipage}
}
\end{center}
This implies that there is at most one splitting index, from which Morotti's observation follows immediately: minimality implies that every $i \in I$ with $E_i D \neq 0$ is a splitting index.
It also supplies a little extra information
about the action of
$z_i(u)$, which allows us to understand how splitting behaves under reflection in an $\sl_2$-string.

The Main Theorem is then proved in \cref{sec:proofs}.
The argument begins by
choosing a counterexample of the form \cref{eq:extension} of minimal defect and,
among those, of minimal height. Minimality
implies that $E_i D\ne0$ for a unique $i\in I$. For a suitable choice of a neighbour $j\in \{i\pm 1\}$, we apply $F_j^{(t)}$
for $t \coloneq \varphi_j(D) = \max\{k \geq 0\:|\:F_j^k D \neq 0\}$ to obtain
a new self-extension $0 \rightarrow q^{2d} D' \rightarrow \selfext' \rightarrow D' \rightarrow 0$ 
of an
irreducible module in a block of the same defect. The remaining
calculation, which is the counterpart of
\cite[Prop.~3.2]{boehmlerSelfextensionsSimple2026}, uses the bubble slide relation to show that $c_i(\selfext')=c_j(\selfext')=c_i(\selfext)\ne0$
(\cref{prop:neighbour}). 
Thus, $i$ is not a splitting index for the new extension. The choice of $j$ ensures that $D'$ lies in the interior of its $i$-string. Restricting to the end of this string therefore produces a non-split self-extension in a block of strictly smaller defect, contradicting minimality.

We have also formalized the proof of the \cref{thm:main} and the \cref{thm:hecke} in Lean in the repository
\url{https://github.com/bwebste/KleshchevMartinLean}.  The README there provides more details.

\medskip
\noindent
{\em AI Declaration.} 
We used Claude and ChatGPT extensively throughout this research. The text was mostly written and carefully edited by the authors, and proofread thoroughly using the AI tools.

\setcounter{section}{1}
\section{Background about KLR algebras}
\label{sec:cats}

In this preliminary section, we recall well-known results about the
representation theory of
cyclotomic KLR algebras. The general setup is similar to that of \cite{BK-gradedllt}, but we take a slightly more modern viewpoint based around the general framework of 2-representations of Kac--Moody 2-categories
from \cite{Rou2KM}. The survey article \cite{brundanCategoricalActions2016} may also be a useful reference for the latter.

\subsection{Kac--Moody combinatorics}\label{SS:root-crystal-defect}

Fix $e\geq 2$ and let $I\coloneq\Z/e\Z$.
Let $(a_{i,j})_{i,j\in I}$ be the Cartan matrix of type $A^{(1)}_{e-1}$:
\begin{equation}
a_{i,j}\coloneq 2 \delta_{i,j} - \delta_{i,j+1}-\delta_{i,j-1}.
\end{equation}
We also fix a choice of root datum, taking the {\em weight lattice} $\wts$ to be the free Abelian group
\begin{equation}
\wts \coloneq \Z\delta
\oplus \bigoplus_{i \in I} \Z \Lambda_i.
\end{equation}
We refer to $\delta$ as the {\em null root},
and $\Lambda_i$ is the $i$th {\em fundamental weight}.
The {\em coweight lattice} 
\begin{equation}
\wts^\vee \coloneq \Hom_\Z(\wts,\Z)
= \Z \mathsf{d} \oplus \bigoplus_{i \in I} \Z h_i
\end{equation} 
has basis given
by the {\em simple coroots}
$h_i\colon \wts\rightarrow \Z$ defined by
$h_i(\delta) = 0$ and $h_i(\Lambda_j) = \delta_{i,j}$ for all $i,j \in I$, and the {\em scaling element}
$\mathsf{d}\colon \wts \rightarrow \Z$ defined by
$\mathsf{d}(\delta)=1$ and $\mathsf{d}(\Lambda_i) = 0$ for all $i$.
The {\em simple roots}
$\alpha_i\:(i \in I)$ are defined by
\begin{equation}\label{taps}
\alpha_i \coloneq \delta_{i,0}\; \delta + \sum_{j \in I} a_{i,j} \Lambda_j.
\end{equation}
Let $Q \coloneq \bigoplus_{i \in I}
\Z \alpha_i$ be the root lattice
with positive cone $Q_+ \coloneq \bigoplus_{i \in I} \N \alpha_i$.
Let 
\begin{equation}
X_+ \coloneq \{\lambda \in X\:|\:h_i(\lambda) \geq 0\text{ for all }i \in I\}
\end{equation}
be the set of dominant weights.
Let $(-,-)\colon \wts\times \wts\rightarrow \Q$
be the symmetric bilinear form with
\begin{align}\label{tops}
(\alpha_i,\lambda) &=
h_i(\lambda),&(\Lambda_0,\lambda) &= \mathsf{d}(\lambda)
\end{align}
for $\lambda \in \wts$.
We write $|\hspace{-1.3pt}|\lambda|\hspace{-1.3pt}|^2$
for $(\lambda,\lambda)$.

\begin{center}
\fbox{
\begin{minipage}{0.57\textwidth}
For the remainder of the article, 
we fix a choice of $\Lambda \in X_+$.
\end{minipage}
}
\end{center}

Let $\mathfrak{g}$ be the Kac--Moody Lie algebra $\widehat{\sl}_e(\C)$ associated to the root datum just described. It is a Lie algebra over $\C$ generated by
$e_i, f_i, h_i\:(i \in I)$ and $\mathsf{d}$, subject to the usual Kac--Moody relations; see \cite{kacInfinitedimensionalLie1990}.
Let $V(\Lambda)$ be the irreducible highest-weight module for $\mathfrak{g}$ of highest weight $\Lambda$.
Following \cite[(3.11)]{BK-gradedllt}, the \emph{defect} of $\beta\in Q$ relative to the fixed choice of $\Lambda$ is
\begin{equation}
\defect(\beta)\coloneq \big(|\hspace{-1.3pt}|\Lambda|\hspace{-1.3pt}|^2-
|\hspace{-1.3pt}|\Lambda-\beta|\hspace{-1.3pt}|^2\big)/2= (\Lambda,\beta)-(\beta,\beta)/2.
\end{equation}
If $\Lambda-\beta$ is a weight of
$V(\Lambda)$ then $\defect(\beta) \geq 0$ thanks to \cite[Prop.~11.4(a)]{kacInfinitedimensionalLie1990}.
Take $i \in I$, $n \in \Z$ and $\beta \in Q$. Expanding the definition of the defect using that
$(\al_i,\al_i)=2$ and $(\Lambda - \beta, \al_i) = h_i(\Lambda - \beta)$,
we obtain
\begin{equation}\label{eq:defect}
\defect(\beta+n\alpha_i)=\defect(\beta)+
n h_i(\Lambda-\beta)-n^2.
\end{equation}
Given $r,s \in \N$ with
$h_i(\Lambda-\beta) = s-r$, the identity
\cref{eq:defect} shows that
\begin{equation}\label{eq:defect-ends}
\defect(\beta-r\alpha_i) = \defect(\beta+s\alpha_i) = \defect(\beta)-rs.
\end{equation}

\subsection{The Kac--Moody 2-category}\label{SS:two-category}
This paper is about the categorification of the highest-weight representation $V(\Lambda)$ defined by cyclotomic quotients of the KLR algebra of type $A_{e-1}^{(1)}$. We will view this categorification as a 2-representation of the {\em Kac--Moody 2-category} $\UU(\mathfrak{g})$ of Khovanov and Lauda \cite{KhovanovLauda-2010} and Rouquier \cite{Rou2KM}.
To define $\UU(\mathfrak{g})$, essentially following Rouquier's approach, let
\begin{align}
t_{i,j} &\coloneq \begin{cases}
-1&\text{if }j=i-1\\
1&\text{otherwise,}
\end{cases}&
Q_{i,j}(x,y)&\coloneq
\begin{cases}
t_{i,j} (x-y)^{-a_{i,j}}&\text{if $i \neq j$}\\
0 & \text{if } i=j
\end{cases}
\end{align}
for $i,j \in I$.
Then
$\UU(\mathfrak{g})$ is the
graded $\kk$-linear 2-category
with object set $\wts$, generating $1$-morphisms
\begin{align}
E_i \one_\lambda =\one_{\lambda+\alpha_i} E_i &\colon \lambda \to \lambda + \alpha_i,&
\one_{\lambda} F_i = F_i \one_{\lambda+\alpha_i} &\colon \lambda+\alpha_i \to \lambda
\end{align}
for $\lambda \in \wts$ and $i \in I$,
with identity 2-endomorphisms represented by the upward and downward strings
$\begin{tikzpicture}[KM,anchorbase]
\draw[-to] (0,-0.2)\botlabel{i} -- (0,0.2);
\region{-0.4,0}{\lambda+\alpha_i};
\region{0.2,0}{\lambda};
\end{tikzpicture}$ and
$\begin{tikzpicture}[KM,anchorbase]
\draw[to-] (0,-0.2) \botlabel{i}-- (0,0.2);
\region{-0.23,0}{\lambda};
\region{0.4,0}{\lambda+\alpha_i};
\end{tikzpicture}\ $, respectively,
and the four families of generating 2-morphisms
displayed in \cref{table1}.
\begin{table}
\begin{align*}
\begin{array}{|l|c|}
\hline
\hspace{13mm}\text{Generator}&\text{Degree}\\
\hline
\ \ \begin{tikzpicture}[KM,centerzero]
\draw[-to] (0,-0.3) \botlabel{i} -- (0,0.3);
\opendot{0,0};
\region{0.23,0}{\lambda};
\node at (0,.3) {$\phantom x$};
\end{tikzpicture}\
\colon E_i \one_\lambda \Rightarrow E_i \one_\lambda&2 \\
\,\begin{tikzpicture}[KM,centerzero,scale=.9]
\draw[-to] (-0.3,-0.3) \botlabel{i} -- (0.3,0.3);
\draw[-to] (0.3,-0.3) \botlabel{j} -- (-0.3,0.3);
\region{0.38,0}{\lambda};
\node at (0,.3) {$\phantom x$};
\end{tikzpicture}
\;\colon E_i E_j \one_\lambda \Rightarrow E_j E_i \one_\lambda
&-a_{i,j}\\
\:\begin{tikzpicture}[KM,centerzero]
\draw[-to] (-0.25,-0.15) \botlabel{i} to [out=90,in=90,looseness=3](0.25,-0.15);
\region{0.45,0.1}{\lambda};
\node at (0,.3) {$\phantom.$};
\node at (0,-.4) {$\phantom.$};
\end{tikzpicture}
\colon E_i F_i \one_\lambda \Rightarrow \one_\lambda
&1-h_i(\lambda)\\
\:\begin{tikzpicture}[KM,centerzero]
\draw[-to] (-0.25,0.15) \toplabel{i} to[out=-90,in=-90,looseness=3] (0.25,0.15);
\region{0.45,-.1}{\lambda};
\node at (0,.2) {$\phantom.$};\node at (0,-.3) {$\phantom.$};
\end{tikzpicture}
\colon \one_\lambda \Rightarrow F_i E_i \one_\lambda
&1+h_i(\lambda)
\\
\hline
\end{array}
\end{align*}
\caption{Generating 2-morphisms of the Kac--Moody 2-category}\label{table1}
\end{table}
The generating 2-morphisms are subject to relations which we will formulate
using string calculus, adopting the following general conventions:
\begin{itemize}
\item
We will usually only label one of the 2-cells in a string diagram with a weight---the others can then be worked out implicitly. When we omit
{\em all} labels in 2-cells, it should be understood that we are discussing something that holds
for all possible choices of labels.
\item
When a dot is labelled by a multiplicity,
we mean to take its power under vertical composition.
For a polynomial
$f(x) = \sum_{r=0}^n c_r x^r \in \kk[x]$, we use the
shorthand
\begin{equation*}\label{singlepin}
\begin{tikzpicture}[KM,centerzero]
\draw[-] (0,-0.3) -- (0,0.3);
\pin{0,0}{-.7,0}{f(x)};
\end{tikzpicture}
= \begin{tikzpicture}[KM,centerzero]
\draw[-] (0,-0.3) -- (0,0.3);
\pin{0,0}{.7,0}{f(x)};
\end{tikzpicture}\
\coloneq
\sum_{r=0}^n c_r\
\begin{tikzpicture}[KM,centerzero]
\draw[-] (0,-0.3) -- (0,0.3);
\multopendot{0,0}{west}{r};
\end{tikzpicture}
\end{equation*}
to ``pin'' $f(x)$ to a dot on a string.
We use similar notation for double pins involving polynomials in $\kk[x,y]$
and triple pins involving polynomials in $\kk[x,y,z]$, with the variables in alphabetic order corresponding
to the dots ordered from left to right.
\end{itemize}
The first relations are
the \emph{KLR relations}:
\begin{align}
\begin{tikzpicture}[KM,centerzero]
\draw[-to] (-0.3,-0.3) \botlabel{i} -- (0.3,0.3);
\draw[-to] (0.3,-0.3) \botlabel{j} -- (-0.3,0.3);
\opendot{-0.15,-0.15};
\end{tikzpicture}
-
\begin{tikzpicture}[KM,centerzero]
\draw[-to] (-0.3,-0.3) \botlabel{i} -- (0.3,0.3);
\draw[-to] (0.3,-0.3) \botlabel{j} -- (-0.3,0.3);
\opendot{0.15,0.15};
\end{tikzpicture}
&= \delta_{i,j}  \
\begin{tikzpicture}[KM,centerzero]
\draw[-to] (-0.2,-0.3) \botlabel{i} -- (-0.2,0.3);
\draw[-to] (0.2,-0.3) \botlabel{i} -- (0.2,0.3);
\end{tikzpicture} = \begin{tikzpicture}[KM,centerzero]
\draw[-to] (-0.3,-0.3) \botlabel{i} -- (0.3,0.3);
\draw[-to] (0.3,-0.3) \botlabel{j} -- (-0.3,0.3);
\opendot{-0.15,0.15};
\end{tikzpicture}
-
\begin{tikzpicture}[KM,centerzero]
\draw[-to] (-0.3,-0.3) \botlabel{i} -- (0.3,0.3);
\draw[-to] (0.3,-0.3) \botlabel{j} -- (-0.3,0.3);
\opendot{0.15,-0.15};
\end{tikzpicture} \ ,\label{dotslide}\\\label{quadratic}
\begin{tikzpicture}[KM,centerzero,scale=1.1]
\draw[-to] (-0.2,-0.4) \botlabel{i} to[out=45,in=down] (0.15,0) to[out=up,in=-45] (-0.2,0.4);
\draw[-to] (0.2,-0.4) \botlabel{j} to[out=135,in=down] (-0.15,0) to[out=up,in=225] (0.2,0.4);
\end{tikzpicture}
&=
\begin{tikzpicture}[KM,centerzero,scale=1.1]
\draw[-to] (-0.2,-0.4) \botlabel{i} -- (-0.2,0.4);
\draw[-to] (0.2,-0.4) \botlabel{j} -- (0.2,0.4);
\pinpin{0.2,0}{-0.2,0}{-1.1,0}{Q_{i,j}(x,y)};
\end{tikzpicture}\ ,\\\label{braid}
\begin{tikzpicture}[KM,centerzero,scale=1.1]
\draw[-to] (-0.4,-0.4) \botlabel{i} -- (0.4,0.4);
\draw[-to] (0,-0.4) \botlabel{j} to[out=135,in=down] (-0.32,0) to[out=up,in=225] (0,0.4);
\draw[-to] (0.4,-0.4) \botlabel{k} -- (-0.4,0.4);
\end{tikzpicture}
\ -\
\begin{tikzpicture}[KM,centerzero,scale=1.1]
\draw[-to] (-0.4,-0.4) \botlabel{i} -- (0.4,0.4);
\draw[-to] (0,-0.4) \botlabel{j} to[out=45,in=down] (0.32,0) to[out=up,in=-45] (0,0.4);
\draw[-to] (0.4,-0.4) \botlabel{k} -- (-0.4,0.4);
\end{tikzpicture}
&=\delta_{i,k}\
\begin{tikzpicture}[KM,centerzero,scale=1.1]
\draw[-to] (-0.3,-0.4) \botlabel{i} -- (-0.3,0.4);
\draw[-to] (0,-0.4) \botlabel{j} -- (0,0.4);
\draw[-to] (0.3,-0.4) \botlabel{i} -- (0.3,0.4);
\pinpinpin{.3,0}{0,0}{-.3,0}{-1.7,0}{
\frac{Q_{i,j}(x,y)-Q_{i,j}(z,y)}{x-z}};
\end{tikzpicture}\ .
\end{align}
Next, we impose the \emph{right adjunction relations}, which
imply that $\one_\lambda F_i$ is right dual to $E_i \one_\lambda$:
\begin{align}\label{rightadj}
\begin{tikzpicture}[KM,centerzero,scale=1.2]
\draw[-to] (-0.3,0.4) -- (-0.3,0) arc(180:360:0.15) arc(180:0:0.15) -- (0.3,-0.4) \botlabel{i};
\end{tikzpicture}
&=
\begin{tikzpicture}[KM,centerzero,scale=1.2]
\draw[to-] (0,-0.4) \botlabel{i} -- (0,0.4);
\end{tikzpicture}
\ ,&
\begin{tikzpicture}[KM,centerzero,scale=1.2]
\draw[-to] (-0.3,-0.4) \botlabel{i}-- (-0.3,0) arc(180:0:0.15) arc(180:360:0.15) -- (0.3,0.4);
\end{tikzpicture}
&=
\begin{tikzpicture}[KM,centerzero,scale=1.2]
\draw[-to] (0,-0.4) \botlabel{i} -- (0,0.4);
\end{tikzpicture}\ .
\end{align}
Finally, we have the
\emph{inversion relations}, which assert that
\begin{equation}\label{thismatrix}
\begin{tikzpicture}[KM,centerzero]
\draw[-to] (-0.3,-0.3) \botlabel{j}-- (0.3,0.3);
\draw[to-] (0.3,-0.3) \botlabel{i} -- (-0.3,0.3);
\region{0.38,0.02}{\lambda};
\end{tikzpicture}
\coloneq
\begin{tikzpicture}[KM,centerzero,scale=1.2]
\draw[-to] (0.1,-0.3)\botlabel{j} \braidup (-0.1,0.3);
\draw[-to] (-0.4,0.3) -- (-0.4,0.1) to[out=down,in=left] (-0.2,-0.2) to[out=right,in=left] (0.2,0.2) to[out=right,in=up] (0.4,-0.1)  -- (0.4,-0.3)\botlabel{i};
\region{0.6,0}{\lambda};
\end{tikzpicture}:
E_j F_i \one_\lambda \Rightarrow F_i E_j \one_\lambda\end{equation}
is an isomorphism for all $\lambda \in \wts$ and $i \neq j$, as are the following matrices
in the additive envelope of $\UU(\mathfrak{g})$
for all $\lambda \in \wts$ and $i \in I$:
\begin{equation}
M_{\lambda;i} \coloneq
\begin{dcases}
\begin{pmatrix}
\begin{tikzpicture}[KM,centerzero]
\draw[-to] (-0.25,-0.25) \botlabel{i}-- (0.25,0.25);
\draw[to-] (0.25,-0.25) \botlabel{i} -- (-0.25,0.25);
\region{0.35,0.02}{\lambda};
\end{tikzpicture} &
\begin{tikzpicture}[KM,centerzero]
\draw[-to] (-0.25,0.15) \toplabel{i} to[out=-90,in=-90,looseness=3] (0.25,0.15);
\region{-0.45,-.1}{\lambda};
\node at (0,.2) {$\phantom.$};\node at (0,-.3) {$\phantom.$};
\end{tikzpicture}
&
\begin{tikzpicture}[KM,centerzero]
\draw[-to] (-0.25,0.15) \toplabel{i} to[out=-90,in=-90,looseness=3] (0.25,0.15);
\region{-0.45,-.1}{\lambda};
\node at (0,.2) {$\phantom.$};\node at (0,-.3) {$\phantom.$};
\opendot{0.23,-0.03};
\end{tikzpicture}
&\!\!\cdots\!\!
&
\begin{tikzpicture}[KM,centerzero]
\draw[-to] (-0.25,0.15) \toplabel{i} to[out=-90,in=-90,looseness=3] (0.25,0.15);
\region{-0.45,-.1}{\lambda};
\node at (0,.2) {$\phantom.$};\node at (0,-.3) {$\phantom.$};
\multopendot{0.23,-0.03}{west}{-h_i(\lambda)-1};
\end{tikzpicture}
\end{pmatrix}\phantom{_T}
&\text{if } h_i(\lambda) \leq 0\\
\begin{pmatrix}
\begin{tikzpicture}[KM,centerzero]
\draw[-to] (-0.25,-0.25) \botlabel{i}-- (0.25,0.25);
\draw[to-] (0.25,-0.25)\botlabel{i}  -- (-0.25,0.25);
\region{0.38,0.02}{\lambda};
\end{tikzpicture} &
\begin{tikzpicture}[KM,centerzero]
\draw[-to] (-0.25,-0.15) \botlabel{i} to [out=90,in=90,looseness=3](0.25,-0.15);
\region{0.45,0.1}{\lambda};
\node at (0,.3) {$\phantom.$};
\node at (0,-.4) {$\phantom.$};
\end{tikzpicture}
&
\begin{tikzpicture}[KM,centerzero]
\draw[-to] (-0.25,-0.15) \botlabel{i} to [out=90,in=90,looseness=3](0.25,-0.15);
\region{0.45,0.1}{\lambda};
\node at (0,.3) {$\phantom.$};
\node at (0,-.4) {$\phantom.$};
\opendot{-0.23,.03};
\end{tikzpicture}
&
\!\!\!\cdots\!\!\!
&
\begin{tikzpicture}[KM,centerzero]
\draw[-to] (-0.25,-0.15) \botlabel{i} to [out=90,in=90,looseness=3](0.25,-0.15);
\region{0.45,0.1}{\lambda};
\node at (0,.3) {$\phantom.$};
\node at (0,-.4) {$\phantom.$};
\multopendot{-0.23,.03}{east}{h_i(\lambda)-1};
\end{tikzpicture}
\end{pmatrix}^\transpose\phantom{_T}
&\text{if } h_i(\lambda) > 0.
\end{dcases}
\end{equation}
When $h_i(\lambda)=0$, $M_{\lambda;i}$ is a $1\times 1$ matrix consisting only of the rightward crossing.

To normalize the remaining generators, we use a cyclic normalization
following the idea of \cite{BeliakovaHabiroLaudaWebster-2016}.
Since the simple roots are linearly independent, we can choose functions
$\sigma_i\colon \wts\to\{\pm1\}$ for $i \in I$ such that
\begin{equation}\label{eq:normalization}
\sigma_i(\lambda+\alpha_j) = t_{i,j}\,\sigma_i(\lambda)
\end{equation}
for all $\lambda \in \wts$ and $j \in I$. For example, on the coset $\Lambda+Q$, we can take
$\sigma_i\big(\Lambda+\sum_{j\in I}m_j\alpha_j\big)\coloneq(-1)^{m_{i-1}}$.
Then we introduce some additional diagrammatic shorthands:
\begin{itemize}
\item
Let
$\begin{tikzpicture}[KM,centerzero]
\draw[-to] (0.25,-0.25) \botlabel{j} -- (-0.25,0.25);
\draw[to-] (-0.25,-0.25) \botlabel{i} -- (0.25,0.25);
\region{0.33,0}{\lambda};
\end{tikzpicture}$
be
$\Big(\begin{tikzpicture}[KM,centerzero]
\draw[to-] (0.25,-0.25)\botlabel{i}  -- (-0.25,0.25);
\draw[-to] (-0.25,-0.25) \botlabel{j} -- (0.25,0.25);
\region{0.33,0}{\lambda};
\end{tikzpicture}\Big)^{-1}$ if $i \neq j$,
or the first entry of the matrix $-M_{\lambda;i}^{-1}$ if $i=j$.
\item
Let
$\begin{tikzpicture}[KM,centerzero]
\draw[to-] (-0.25,-0.15) \botlabel{i} to [out=90,in=90,looseness=3](0.25,-0.15);
\region{0.45,0.1}{\lambda};
\node at (0,.3) {$\phantom.$};
\node at (0,-.4) {$\phantom.$};
\end{tikzpicture}$
be the last entry of $\sigma_i(\lambda)
M_{\lambda;i}^{-1}$ if $h_i(\lambda) < 0$ or $-\sigma_i(\lambda)
\left( \begin{tikzpicture}[KM,centerzero,scale=1.2]
\draw[to-] (-.2,-.3)\botlabel{i} to [out=90,in=-90,looseness=1] (.15,.15) to [out=90,in=90,looseness=1.7] (-.15,.15) to [out=-90,in=90,looseness=1] (.2,-.3);
\multopendot{-0.14,0.15}{east}{h_i(\lambda)};
\region{0.4,0}{\lambda};
\end{tikzpicture}\right)$ if $h_i(\lambda) \geq 0$.
\item Let $\begin{tikzpicture}[KM,centerzero]
\draw[to-] (-0.25,0.15) \toplabel{i} to[out=-90,in=-90,looseness=3] (0.25,0.15);
\region{0.45,-.1}{\lambda};
\node at (0,.2) {$\phantom.$};\node at (0,-.3) {$\phantom.$};
\end{tikzpicture}$
be the last entry of $\sigma_i(\lambda)M_{\lambda;i}^{-1}$ if $h_i(\lambda) > 0$ or
$\sigma_i(\lambda)\begin{tikzpicture}[KM,centerzero,scale=1.2]
\draw[to-] (-.2,.3)\toplabel{i} to [out=-90,in=90,looseness=1] (.15,-.15) to [out=-90,in=-90,looseness=1.7] (-.15,-.15) to [out=90,in=-90,looseness=1] (.2,.3);
\multopendot{0.14,-0.15}{west}{-h_i(\lambda)};
\region{-0.4,0}{\lambda};
\end{tikzpicture}$ if $h_i(\lambda) \leq 0$.
\item
Let $\begin{tikzpicture}[KM,centerzero,scale=1.1]
\draw[to-] (0,-0.4)\botlabel{i} -- (0,0.4);
\opendot{0,0};
\end{tikzpicture}
\coloneq
\begin{tikzpicture}[KM,centerzero,scale=1.1]
\draw[to-] (0.3,-0.4) \botlabel{i}-- (0.3,0) arc(0:180:0.15) arc(360:180:0.15) -- (-0.3,0.4);
\opendot{0,0};
\end{tikzpicture}=
\begin{tikzpicture}[KM,centerzero,scale=1.1]
\draw[-to] (0.3,0.4) -- (0.3,0) arc(360:180:0.15) arc(0:180:0.15) -- (-0.3,-0.4)\botlabel{i};
\opendot{0,0};
\end{tikzpicture}\ $ and
$\begin{tikzpicture}[KM,centerzero]
\draw[to-] (0.3,-0.3) \botlabel{j}-- (-0.3,0.3) ;
\draw[to-] (-0.3,-0.3) \botlabel{i}-- (0.3,0.3) ;
\end{tikzpicture} \coloneq
\begin{tikzpicture}[KM,centerzero,scale=1.2]
\draw[to-] (0.1,-0.3)\botlabel{i} \braidup (-0.1,0.3);
\draw[-to] (-0.4,0.3) -- (-0.4,0.1) to[out=down,in=left] (-0.2,-0.2) to[out=right,in=left] (0.2,0.2) to[out=right,in=up] (0.4,-0.1)  -- (0.4,-0.3)\botlabel{j};
\end{tikzpicture}=
\begin{tikzpicture}[KM,centerzero,scale=1.2]
\draw[to-] (-0.1,-0.3)\botlabel{j} \braidup (0.1,0.3);
\draw[-to] (0.4,0.3) -- (0.4,0.1) to[out=down,in=right] (0.2,-0.2) to[out=left,in=right] (-0.2,0.2) to[out=left,in=up] (-0.4,-0.1)  -- (-0.4,-0.3)\botlabel{i};
\end{tikzpicture}\ $.
\end{itemize}
With this normalization, the graphical calculus is invariant under planar isotopy.
In particular, the equalities in the definitions just given hold, and
rotating the KLR relations gives the following relations for downward dots and crossings:
\begin{align}
\begin{tikzpicture}[KM,centerzero]
\draw[to-] (-0.3,-0.3) \botlabel{i} -- (0.3,0.3);
\draw[to-] (0.3,-0.3) \botlabel{j} -- (-0.3,0.3);
\opendot{0.15,0.15};
\end{tikzpicture}
-
\begin{tikzpicture}[KM,centerzero]
\draw[to-] (-0.3,-0.3) \botlabel{i} -- (0.3,0.3);
\draw[to-] (0.3,-0.3) \botlabel{j} -- (-0.3,0.3);
\opendot{-0.15,-0.15};
\end{tikzpicture}
&= \delta_{i,j}  \
\begin{tikzpicture}[KM,centerzero]
\draw[to-] (-0.2,-0.3) \botlabel{i} -- (-0.2,0.3);
\draw[to-] (0.2,-0.3) \botlabel{i} -- (0.2,0.3);
\end{tikzpicture} =
\begin{tikzpicture}[KM,centerzero]
\draw[to-] (-0.3,-0.3) \botlabel{i} -- (0.3,0.3);
\draw[to-] (0.3,-0.3) \botlabel{j} -- (-0.3,0.3);
\opendot{0.15,-0.15};
\end{tikzpicture}-
\begin{tikzpicture}[KM,centerzero]
\draw[to-] (-0.3,-0.3) \botlabel{i} -- (0.3,0.3);
\draw[to-] (0.3,-0.3) \botlabel{j} -- (-0.3,0.3);
\opendot{-0.15,0.15};
\end{tikzpicture}\ ,\label{dotslidedown}\\\label{quadraticdown}
\begin{tikzpicture}[KM,centerzero,scale=1.1]
\draw[to-] (-0.2,-0.4) \botlabel{i} to[out=45,in=down] (0.15,0) to[out=up,in=-45] (-0.2,0.4);
\draw[to-] (0.2,-0.4) \botlabel{j} to[out=135,in=down] (-0.15,0) to[out=up,in=225] (0.2,0.4);
\end{tikzpicture}
&=
\begin{tikzpicture}[KM,centerzero,scale=1.1]
\draw[to-] (-0.2,-0.4) \botlabel{i} -- (-0.2,0.4);
\draw[to-] (0.2,-0.4) \botlabel{j} -- (0.2,0.4);
\pinpin{0.2,0}{-0.2,0}{-1.1,0}{Q_{i,j}(x,y)};
\end{tikzpicture}\ ,\\\label{braiddown}
\begin{tikzpicture}[KM,centerzero,scale=1.1]
\draw[to-] (-0.4,-0.4) \botlabel{i} -- (0.4,0.4);
\draw[to-] (0,-0.4) \botlabel{j} to[out=45,in=down] (0.32,0) to[out=up,in=-45] (0,0.4);
\draw[to-] (0.4,-0.4) \botlabel{k} -- (-0.4,0.4);
\end{tikzpicture}
\ -\
\begin{tikzpicture}[KM,centerzero,scale=1.1]
\draw[to-] (-0.4,-0.4) \botlabel{i} -- (0.4,0.4);
\draw[to-] (0,-0.4) \botlabel{j} to[out=135,in=down] (-0.32,0) to[out=up,in=225] (0,0.4);
\draw[to-] (0.4,-0.4) \botlabel{k} -- (-0.4,0.4);
\end{tikzpicture}
&=\delta_{i,k}\
\begin{tikzpicture}[KM,centerzero,scale=1.1]
\draw[to-] (-0.3,-0.4) \botlabel{i} -- (-0.3,0.4);
\draw[to-] (0,-0.4) \botlabel{j} -- (0,0.4);
\draw[to-] (0.3,-0.4) \botlabel{i} -- (0.3,0.4);
\pinpinpin{.3,0}{0,0}{-.3,0}{-1.7,0}{
\frac{Q_{i,j}(x,y)-Q_{i,j}(z,y)}{x-z}};
\end{tikzpicture}\ .
\end{align}
The leftward cup and cap satisfy the left adjunction relations obtained from \cref{rightadj} by reversing orientations;
see \cite[Th.~4.3]{brundanDefinitionKac2016}.
So $\one_\lambda F_i$ is also left dual to $E_i \one_\lambda$.

In \cite{brundanHeisenbergKacMoody2020},
we introduced some generating function techniques to work with the defining relations of $\UU(\mathfrak{g})$.
Our generating functions are formal Laurent series in $u^{-1}$. In this paper, we just need the generating functions for dotted bubbles denoted
\begin{align}
\label{bubblegeneratingfunction1}
\begin{tikzpicture}[KM,baseline=-1mm]
\draw[to-] (-0.25,0) arc(180:-180:0.25);
\strand{0,0}{i};
\region{0.95,0}{\lambda};
\node at (.55,0) {$(u)$};
\end{tikzpicture}
&\in
u^{h_i(\lambda)}\,\id_{\one_\lambda}
+ u^{h_i(\lambda)-1} \End_{\UU(\mathfrak{g})}(\one_\lambda)\llbracket u^{-1}\rrbracket,\\
\begin{tikzpicture}[KM,baseline=-1mm]
\draw[-to] (-0.25,0) arc(180:-180:0.25);
\strand{0,0}{i};
\region{0.95,0}{\lambda};
\node at (.55,0) {$(u)$};
\end{tikzpicture}
&\in
u^{-h_i(\lambda)}\,\id_{\one_\lambda}
+ u^{-h_i(\lambda)-1} \End_{\UU(\mathfrak{g})}(\one_\lambda)\llbracket u^{-1}\rrbracket.
\label{bubblegeneratingfunction2}
\end{align}
By definition, these
are the unique formal Laurent series of this form with $u^{-n-1}$-coefficients for $n \geq 0$ equal to the normalized dotted bubbles
$\sigma_i(\lambda)\ \ \begin{tikzpicture}[KM,baseline=-1mm]
\draw[to-] (-0.25,0) arc(180:-180:0.25);
\strand{0,0}{i};
\multopendot{.25,0}{west}{n};
\region{0.75,0}{\lambda};
\end{tikzpicture}$
and
$\sigma_i(\lambda)\begin{tikzpicture}[KM,baseline=-1mm]
\draw[-to] (0.25,0) arc(360:0:0.25);
\strand{0,0}{i};
\multopendot{-.25,0}{east}{n};
\region{0.5,0}{\lambda};
\end{tikzpicture}$, respectively, such that
\begin{align}
\label{infgrass}
\begin{tikzpicture}[KM,centerzero,scale=1]
\draw[to-] (-0.68,0) arc(180:-180:0.25);
\node[black] at (0.1,0) {$(u)$};
\strand{-.43,0}{i};
\end{tikzpicture}\:
\begin{tikzpicture}[KM,centerzero,scale=1]
\draw[-to] (-.25,0) arc(180:-180:0.25);
\node[black] at (0.54,0) {$(u)$};
\strand{0,0}{i};
\end{tikzpicture} &= 1.
\end{align}
These bubble generating functions, being monic, are independent of the choice of the functions $\sigma_i$.
Extending the pin notation to formal Laurent series in $u^{-1}$ in the obvious way,
the following {\em bubble slide relations} will play an important role later on:
\begin{align}
\label{bubslide}
\begin{tikzpicture}[KM,anchorbase,scale=.9]
\draw[-to] (-0.6,-0.5)\botlabel{j} to (-0.6,0.5);
\draw[to-] (-0.25,0) arc(180:-180:0.25);
\strand{0,0}{i};
\node at (.55,0) {$(u)$};
\end{tikzpicture}
&=
\begin{tikzpicture}[KM,anchorbase,scale=.9]
\draw[to-] (-0.25,0) arc(180:-180:0.25);
\strand{0,0}{i};
\node at (.55,0) {$(u)$};
\draw[-to] (1,-0.5)\botlabel{j} to (1,0.5);
\pin{1,0}{2.1,0}{(u-x)^{-a_{i,j}}};
\end{tikzpicture}\ ,
&
\begin{tikzpicture}[KM,anchorbase,scale=.9]
\draw[to-] (-0.6,-0.5)\botlabel{j} to (-0.6,0.5);
\draw[to-] (-0.25,0) arc(180:-180:0.25);
\strand{0,0}{i};
\node at (.55,0) {$(u)$};
\end{tikzpicture}&=\begin{tikzpicture}[KM,anchorbase,scale=.9]
\draw[to-] (-0.25,0) arc(180:-180:0.25);
\strand{0,0}{i};
\node at (.55,0) {$(u)$};
\draw[to-] (1,-0.5)\botlabel{j} to (1,0.5);
\pin{1,0}{2.1,0}{(u-x)^{a_{i,j}}};
\end{tikzpicture}\ .
\end{align}
These follow from relations
established originally in \cite{KhovanovLauda-2010}; see
\cite[(3.63)]{brundanHeisenbergKacMoody2020} for their generating function
form.

\subsection{Cyclotomic KLR algebras}\label{sec:KLR}
Now we introduce the 2-representation of $\UU(\mathfrak{g})$ which is the
{\em minimal categorification} of $V(\Lambda)$. We define this in terms of representations of
cyclotomic KLR algebras.
Since we are working with the categorification of a highest-weight module, it is most convenient to work with the KLR algebras whose defining relations match the relations of the downward dots and crossings
from \cref{dotslidedown,quadraticdown,braiddown}.

Take $\beta \in Q_+$ of height $n$,
so $\beta = \sum_{i \in I} m_i \alpha_i$
with $\sum_{i \in I} m_i = n$.
Let $I^\beta$
be the set of words
$\bi = i_1\cdots i_n\in I^n$ with
$\alpha_{i_1}+\cdots+\alpha_{i_n} = \beta$.
We write $s_j(\bi)$ for the word obtained from $\bi$ by interchanging the $j$th and $(j+1)$th letters.
The {\em Khovanov--Lauda--Rouquier algebra} $R_\beta$ is the locally unital\footnote{In fact, it is unital since the set of idempotents is finite.} graded $\kk$-algebra with distinguished mutually orthogonal
idempotents
$e(\bi)$ for $\bi \in I^\beta$, and generators
$$
y_a e(\bi) = e(\bi) y_a,\qquad\psi_b e(\bi)= e(s_b(\bi)) \psi_b
$$
of degrees 2 and $-a_{i_b,i_{b+1}}$, respectively,
for
$\bi \in I^\beta, 1\leq a \leq n$ and $1\leq b < n$.
A full set of relations is as follows:
\begin{align}
y_a y_b e(\bi) &= y_b y_a e(\bi),\\
y_a \psi_b e(\bi) &= \psi_b y_a e(\bi)\text{ if $a \neq b,b+1$},\\
\psi_a\psi_b e(\bi)&=\psi_b\psi_a e(\bi)\text{ if $|a-b|>1$},\\
(y_a\psi_a-\psi_ay_{a+1})e(\bi)&=\delta_{i_a,i_{a+1}}e(\bi)=(\psi_ay_a-y_{a+1}\psi_a)e(\bi),\label{taipeix}\\
\psi_a^2e(\bi)&=Q_{i_a,i_{a+1}}(y_a,y_{a+1})e(\bi),\label{taipeiy}\\
(\psi_{a}\psi_{a+1}\psi_{a}-\psi_{a+1}\psi_{a}\psi_{a+1})e(\bi)&=\delta_{i_a,i_{a+2}}\,\frac{Q_{i_a,i_{a+1}}(y_a,y_{a+1})-Q_{i_a,i_{a+1}}(y_{a+2},y_{a+1})}{y_a-y_{a+2}}\,e(\bi),\label{taipeiz}
\end{align}
for all admissible $a,b$ and $\bi \in I^\beta$.
Our presentation differs from that of \cite[Sec.~2.3]{BK-gradedllt} by replacing $y_a$ by $-y_a$.

To make the connection between $R_\beta$ and $\UU(\mathfrak{g})$, for any $\lambda \in \wts$,
there is a graded algebra homomorphism
\begin{align}\label{wwc}
R_\beta \rightarrow \bigoplus_{\bi, \bj \in I^\beta}
\Hom_{\UU(\mathfrak{g})}
(F_{i_n} \cdots F_{i_1} \one_\lambda,
F_{j_n} \cdots F_{j_1} \one_\lambda)
\end{align}
sending $e(\bi)$ to the idempotent that is the identity endomorphism of
$F_{i_n} \cdots F_{i_1} \one_\lambda$,
and defined on generators by
\begin{align}\label{dune}
y_a e(\bi) &\mapsto
\begin{tikzpicture}[KM,centerzero]
\node at (-.4,0) {$\dots$};
\node at (.4,0) {$\dots$};
\draw[to-] (-.8,-.3) \botlabel{i_n} -- (-.8,.3);
\draw[to-] (-0,-0.3) \botlabel{i_{a}} -- (0,0.3);
\draw[to-] (.8,-.3) \botlabel{i_1} -- (.8,.3);
\region{1.1,0}{\lambda};
\opendot{0,0};
\end{tikzpicture},&
\psi_b e(\bi) &\mapsto
\begin{tikzpicture}[KM,centerzero]
\node at (-.6,0) {$\dots$};
\node at (.6,0) {$\dots$};
\draw[to-] (-1,-.3) \botlabel{i_n} -- (-1,.3);
\draw[to-] (-0.3,-0.3) \botlabel{i_{b+1}} -- (0.3,0.3);
\draw[to-] (0.3,-0.3) \botlabel{i_{b}} -- (-0.3,0.3);
\draw[to-] (1,-.3) \botlabel{i_1} -- (1,.3);
\region{1.3,0}{\lambda};
\end{tikzpicture}.
\end{align}
This follows by comparing
\cref{taipeix,taipeiy,taipeiz} with \cref{dotslidedown,quadraticdown,braiddown},
noting also that we are numbering strings from right to left.
It is well known that the homomorphism \cref{wwc} is injective, although we will not need this subsequently.

The {\em cyclotomic KLR algebra}
$R_\beta^{\Lambda}$ associated to $\Lambda$
is the quotient of $R_\beta$ by the homogeneous
two-sided ideal generated by
$y_1^{h_{i_1}(\Lambda)}e(\bi)$
for all non-empty words
$\bi \in I^\beta$.
These graded algebras were introduced in \cite{KLI}.
By \cite[Cor.~2.2]{BKKL},
$R^{\Lambda}_\beta$
is finite-dimensional.

An important role will be played later on by
certain central elements:
for $i\in I$, let
\begin{equation}\label{zidef}
z_i(u)\coloneq
\sum_{\bj\in I^\beta}
\bigg(\prod_{\substack{1\leq a\leq n\\j_a=i}}(u-y_a)\bigg)e(\bj)
=\sum_{k=0}^{m_i}(-1)^kz_{i,k}u^{m_i-k}
\in R_\beta[u]
\end{equation}
where, as usual, $u$ is a formal variable.
Thus, $z_i(u)$ is a monic polynomial of degree $m_i$, and $z_{i,k} e(\bj)$ is the $k$th elementary symmetric polynomial in the variables
$\{y_a\:|\:a=1,\dots,n\text{ with }j_a=i\}$.
In particular, $z_{i,0}=1$, and $z_{i,k}$ is homogeneous of degree $2k$.
The image of $z_i(u) e(\bj)$
under the homomorphism \cref{wwc}
is the element of $\End_{\UU(\mathfrak{g})}(F_{j_n} \cdots F_{j_1} \one_\lambda)[u]$
obtained
by pinning $u-x$ to every string in the diagram
$$
\begin{tikzpicture}[KM,centerzero,scale=1.2]
\node at (0,0) {$\dots$};
\draw[to-] (-.5,-.3) \botlabel{j_n} -- (-.5,.3);
\draw[to-] (.5,-.3) \botlabel{j_1} -- (.5,.3);
\region{.8,0}{\lambda};
\end{tikzpicture}
$$
which is labelled $i$.
These elements appeared originally in
\cite[(2.35), Ex.~2.8]{KLI}. By
\cite[Th.~2.9]{KLI} (which extends also to the $e=2$ case),
$Z(R_\beta)$ is freely generated by
$\{z_{i,k}\mid i\in I,\ 1\le k\le m_i\}$.

We use the same notation for the images of
the central elements defined in the previous paragraph in the cyclotomic quotient.
Although not needed here, it
is known that the elements $z_{i,k}$ generate the full center of $R^{\Lambda}_\beta$ provided that $\operatorname{char}\kk$ is not a non-zero proper divisor of $e$; see \cite{huCenterConjecture2026}.

\subsection{Induction and restriction functors}\label{SS:2-representation}
Suppose that $\beta \in Q_+$.
Let
$R^{\Lambda}_\beta\gmod$ be the category
of finite-dimensional graded left
$R^{\Lambda}_\beta$-modules
with morphisms that are {\em all} left $R^{\Lambda}_\beta$-module homomorphisms.
For finite-dimensional graded left $R^{\Lambda}_\beta$-modules $V$ and $W$, we have in this category that
\begin{equation}\label{homs}
\Hom(V,W) = \bigoplus_{d \in \Z} \Hom(V,W)_d
\end{equation}
where $\Hom(V,W)_d$ consists of the homomorphisms that are homogeneous of degree $d$, that is, they map $V_r$ to $W_{r+d}$
for all $r \in \Z$.
More generally,
\begin{equation}\label{exts}
\Ext^k(V,W) = \bigoplus_{d \in \Z} \Ext^k(V,W)_d
\end{equation}
for any finite-dimensional graded left $R^{\Lambda}_\beta$-modules $V$ and $W$
and $k \geq 0$. For a graded module $V$, we write $q^d V$ for the same
module with degrees raised by $d$.

Many of the subsequent statements do not require careful tracking of the grading, so we may also work in the Abelian category $R^{\Lambda}_\beta\mmod$
of ungraded finite-dimensional left $R^{\Lambda}_\beta$-modules.
The same notation $\Hom(V,W)$ denotes
morphism spaces in this category
as in the graded setting.
This is not ambiguous:
if $V$ and $W$ are actually graded, the vector space $\Hom(V,W)$ defined in $R^{\Lambda}_\beta\mmod$
is the same vector space as the one from
\cref{homs} defined in $R^{\Lambda}_\beta\gmod$, but the grading has been forgotten.
We adopt a similar convention for
$\Ext^k(V,W)$.

The fundamental theorem about the cyclotomic KLR algebras $R^{\Lambda}_\beta$
is that there is
a 2-representation of
the Kac--Moody 2-category $\UU(\mathfrak{g})$
whose $\lambda$-weight subcategory
is $R^{\Lambda}_\beta\mmod$ if $\lambda = \Lambda - \beta$ for $\beta \in Q_+$,
or the trivial (zero) category otherwise. We will describe the actions of the generating 1- and 2-morphisms in the next few paragraphs.
It follows that
the complexified Grothendieck group
$$
\bigoplus_{\beta \in Q_+} K_0(R^{\Lambda}_\beta\mmod) \otimes_\Z \C
$$
has the structure of an integrable representation of the Kac--Moody algebra $\mathfrak{g}$.
Moreover, this complexified Grothendieck group
is isomorphic
to the representation
$V(\Lambda)$ via the unique isomorphism taking
the one-dimensional
$R^{\Lambda}_0$-module to the distinguished highest-weight vector of $V(\Lambda)$.
In most cases, this was proved in \cite{BK-gradedllt} by translating results about representations of Hecke algebras which were well known at that time. Soon after, direct and much more general proofs were worked out by Kang and Kashiwara; see \cite[Th.~6.2]{KangKashiwara-2012}, and \cite[Th.~4.24]{Rouquier-2012} where the results are formulated using the language of 2-representations as here.
The references work in the graded setting, producing a categorification of
the quantum analogue of $V(\Lambda)$ over $\Z[q,q^{-1}]$, but we will not need these refinements here.

Take $\lambda \in \wts$ of the form
$\lambda = \Lambda-\beta$ for
$\beta = \sum_{i \in I} m_i \alpha_i\in Q_+$ of height $n$. There is a non-unital graded algebra homomorphism
$R_\beta^{\Lambda} \rightarrow
R_{\beta+\alpha_i}^{\Lambda}$
which maps the identity element
$e(\beta) = \sum_{\bj \in I^\beta} e(\bj)$
to the idempotent
\begin{equation}
e(\beta, i)\coloneq \sum_{\bj\in I^\beta}e(j_1,\dots,j_n,i).
\end{equation}
Similarly, assuming that $\beta-\alpha_i \in Q_+$, there is a homomorphism
$R^{\Lambda}_{\beta-\alpha_i} \rightarrow
R^{\Lambda}_{\beta}$.
The functors defining the action of the generating 1-morphisms $F_i \one_\lambda$ and $E_i \one_\lambda$ of $\UU(\mathfrak{g})$
on $R^{\Lambda}_\beta\mmod$ are
the induction and restriction functors defined
on $V \in R^{\Lambda}_\beta\mmod$
as follows:
\begin{align}
F_i V&\coloneq R^{\Lambda}_{\beta+\alpha_i}e(\beta,i)\otimes_{R^{\Lambda}_\beta}V,&
E_i V &\coloneq e(\beta-\alpha_i,i)V,
\end{align}
interpreting $E_i V$ as $0$ if $\beta-\alpha_i \notin Q_+$.
More generally, for $\gamma\in Q_+$ of height $r$ and $\bi \in I^\gamma$,
let
\begin{equation}
e(\beta,\bi) \coloneq
\sum_{\bj \in I^\beta} e(j_1,\dots,j_n,i_1,\dots,i_r).
\end{equation}
Then there is a natural isomorphism
\begin{align}\label{dune2}
F_{i_r} \cdots F_{i_1} V \cong R_{\beta+\gamma}^{\Lambda} e(\beta,\bi) \otimes_{R_\beta^{\Lambda}} V.
\end{align}
This isomorphism identifies
the functor
$F_{i_r} \cdots F_{i_1}\one_\lambda$
with
$R^{\Lambda}_{\beta+\gamma} e(\beta,\bi) \otimes_{R^{\Lambda}_{\beta}} -$.

There are also {\em divided-power functors}
$F_i^{(r)}$ and $E_i^{(r)}$
such that
$F_i^r \cong (F_i^{(r)})^{\oplus r!}$
and $E_i^r \cong (E_i^{(r)})^{\oplus r!}$, ignoring the grading; cf.
\cite[Lem.~5.13]{chuangDerivedEquivalences2008}.
To define these, we observe that
$R_{r \alpha_i}$ is a copy of the nil-Hecke algebra $\NH_r$, which is an $r! \times r!$ matrix algebra over its center.
There are several distinguished choices of homogeneous primitive idempotents in $\NH_r$. For our purposes, it is enough to fix any choice of a homogeneous primitive idempotent in $\NH_r$, hence, in $R_{r \alpha_i}$, denoting the latter by
$e(i^{(r)})$.
Let $e(\beta, i^{(r)})$ be the homogeneous idempotent in $R^{\Lambda}_{\beta+r \alpha_i}$
that is the image of $e(\beta) \otimes e(i^{(r)})$ under the homomorphism
$R_\beta \otimes R_{r \alpha_i} \rightarrow
R_{\beta+r\alpha_i}^{\Lambda}$.
Then
\begin{align}\label{discussionbefore}
F_i^{(r)} V&\coloneq R^{\Lambda}_{\beta+r\alpha_i}e(\beta, i^{(r)})\otimes_{R^{\Lambda}_\beta}V,&
E_i^{(r)} V &\coloneq e(\beta-r\alpha_i,i^{(r)})V,
\end{align}
interpreting $E_i^{(r)} V$ as $0$ if $\beta-r\alpha_i \notin Q_+$.
For $r=0$, both divided powers are the identity functor.
Up to isomorphism, these functors are independent of the choice of $e(i^{(r)})$.
Since the idempotents are homogeneous of degree zero, the same formulas also define graded lifts of the functors,
which are independent
of the choice of $e(i^{(r)})$
up to isomorphism and grading shift.

Forgetting the grading,
the adjunction relations in
$\UU(\mathfrak{g})$ imply that the induction  and restriction functors $F_i$ and $E_i$ are biadjoint. In particular, they are exact. Strictly speaking, in the graded setting, one should incorporate an additional grading shift into the definition of the graded lift of $F_i$
consistent with the degrees of cups and caps in \cref{table1}. This detail is not needed in this article, so we will work with the obvious unshifted graded lifts described already.
The divided powers $F_i^{(r)}$ and $E_i^{(r)}$ are also biadjoint
after forgetting the grading.

The natural transformations defining the actions of the upward dots
and upward crossings
are defined so that
$\begin{tikzpicture}[KM,centerzero,scale=.6]
\draw[-to] (0,-0.3) \botlabel{i} -- (0,0.3);
\opendot{0,0};
\end{tikzpicture}\colon E_i V\rightarrow E_i V$
is left multiplication by $y_n$
and
$\begin{tikzpicture}[KM,centerzero,scale=.6]
\draw[-to] (-0.3,-0.3) \botlabel{i} -- (0.3,0.3);
\draw[-to] (0.3,-0.3) \botlabel{j} -- (-0.3,0.3);
\end{tikzpicture}\colon E_i E_j V \rightarrow E_j E_i V$ is left multiplication by
$t_{i,j}t_{j,i}\psi_{n-1}$.
The natural transformations defining the downward dots and crossings can also be defined explicitly. For example, the downward dot is defined by the endomorphism of
the bimodule $R^{\Lambda}_{\beta+\alpha_i} e(\beta, i)$ defined by right multiplication
by $y_{n+1} e(\beta, i)$.
More generally, under the identification
of $F_{i_r}\cdots F_{i_1} \one_\lambda$ with
the functor defined by tensoring with the bimodule
$R_{\beta+\gamma}^{\Lambda}e(\beta,\bi)$ from \cref{dune2}, the dot from \cref{dune} acts by the bimodule endomorphism defined by right multiplication by $y_{n+a}$, while the crossing from \cref{dune} acts by the bimodule homomorphism
$R_{\beta+\gamma}^{\Lambda}e(\beta,\bi)
\rightarrow
R_{\beta+\gamma}^{\Lambda}e(\beta,s_b(\bi))$
given by right multiplication by $\psi_{n+b}$.

\begin{lemma}\label{lem:central-induction}
Let $\beta\in Q_+$ be of height $n$,
and $V\in R_\beta^{\Lambda}\mmod$ as above. Take $i,j\in I$ and $r\geq 0$.
The endomorphism
defined by the action of $z_i(u)$ satisfies
\[
z_i(u)\big|_{F_j^{(r)}V}
=
\begin{cases}
F_j^{(r)}\bigl(z_i(u)\big|_V\bigr)
& \text{if }i\ne j\\[2mm]
\displaystyle
\prod_{a=1}^r(u-y_{n+a})\,
F_j^{(r)}\bigl(z_i(u)\big|_V\bigr)
& \text{if }i=j.
\end{cases}
\]
In the second case, the notation
$\prod_{a=1}^r(u-y_{n+a})$ should be interpreted as
the restriction to $F_j^{(r)}V$ of
the endomorphism of $F_j^r V$
which corresponds under \cref{dune2}
to the endomorphism of the bimodule
$R_{\beta+r\alpha_j}^{\Lambda} e(\beta, j^r)$
defined by right multiplication by
$\prod_{a=1}^r(u-y_{n+a})$.
\end{lemma}

\begin{proof}
We first prove the lemma with $F_j^{(r)} V$ replaced by $F_j^r V$.
Using the isomorphism \cref{dune2},
it suffices to compute the action
of $z_i(u)$ on $R^{\Lambda}_{\beta+r\alpha_j}
e(\beta,j^r) \otimes_{R^{\Lambda}_\beta} V$.
Since the coefficients of $z_i(u)$ are central, their action is
determined by their action
on the generating vectors $e(\beta,j^r)\otimes v$ for
$v\in V$.
In the product defining $z_i(u)$, the first $n$ strings contribute the action of $z_i(u)$ on the second tensor factor. The last $r$ strings contribute $\prod_{a=1}^{r}(u-y_{n+a})$ on the first tensor factor if $i=j$, and they contribute 1 otherwise.
This proves the identity on $F_j^r V$.

To deduce the result for $F_j^{(r)} V$,
note that the endomorphisms induced
from $V$ commute with
the nil-Hecke
idempotent $e(j^{(r)})$ defining $F_j^{(r)}V$, as does
the endomorphism coming from the central polynomial $\prod_{a=1}^{r}(u-y_a) \in R_{r\alpha_j}[u]$
in the case $i=j$. So the lemma follows by restricting the result in the previous paragraph to this summand.
\end{proof}

\subsection{Branching rules and crystals}\label{SS:branching}
In this subsection, we forget the grading.
Let $B(\Lambda)$ be a set of representatives for the isomorphism 
classes of irreducible $R^{\Lambda}_\beta$-modules
for all $\beta \in Q_+$.
For $\beta\in Q_+$ and an irreducible $R_\beta^{\Lambda}$-module $D$, define
$\wt(D)\coloneq\Lambda-\beta$
and
\begin{align*}
\ep_i(D)&\coloneq\max\{k\in\N\mid E_i^k D\neq0\},&
\varphi_i(D)&\coloneq\max\{k\in\N\mid F_i^k D\neq0\},
\end{align*}
for $i \in I$.
It is clear that $\ep_i(D)$ is finite, and the finiteness of $\varphi_i(D)$ follows from the integrability of $V(\Lambda)$.
By \cite[Prop.~5.20(b)]{chuangDerivedEquivalences2008}, the modules $E_iD$ and $F_iD$, whenever non-zero, have isomorphic irreducible head and socle; see also \cite[Th.~4.31(1)--(2)]{brundanCategoricalActions2016}.
Define
$\tilde e_i D$ to be the representative in $B(\Lambda)$ of $\head E_i D$ when $E_i D\neq0$, and set $\tilde e_iD=0$ otherwise. Define $\tilde f_i D$ similarly using $F_iD$.

\begin{theorem}
The datum
$(B(\Lambda), \tilde e_i, \tilde f_i, \ep_i, \varphi_i, \wt)$ is a realization of Kashiwara's
crystal from \cite{Kashiwara-1991} associated to the irreducible highest-weight module $V(\Lambda)$.
In particular,
\begin{equation}\label{stargate}
\varphi_i(D)-\ep_i(D)=h_i(\wt(D))
\end{equation}
for all $D\in B(\Lambda)$ and $i\in I$.
\end{theorem}

\begin{proof}
This was proved originally by Lauda and Vazirani \cite[Th.~7.5]{LaudaVazirani-2011}. A proof using categorical actions and perfect bases is explained in
\cite[Th.~4.31, Cor.~4.35]{brundanCategoricalActions2016}.
Although \cite{LaudaVazirani-2011,brundanCategoricalActions2016} both assume that the ground field is algebraically closed, the results used here remain valid over $\kk$ because every irreducible $R_\beta^{\Lambda}$-module is absolutely irreducible by \cite[Cor.~3.19]{KLI} (which is valid also when $e=2$).
\end{proof}

The following theorem collects various additional facts about the 
divided-power induction and restriction functors:

\begin{theorem}\label{thm:crystal}
Let $\beta\in Q_+$ have height $n$, let $D$ be an irreducible
$R_\beta^{\Lambda}$-module, and take $i\in I$. Put
$r\coloneq\ep_i(D)$ and $s\coloneq\varphi_i(D)$.
\begin{enumerate}
\item
The modules $E_i^{(r)}D$ and $F_i^{(s)}D$ are irreducible with
$\ep_i(E_i^{(r)}D)=\varphi_i(F_i^{(s)}D)=0$ and
$\varphi_i(E_i^{(r)}D)=\ep_i(F_i^{(s)}D)=r+s$.
\item
For any $0\leq t\leq s$,
$\operatorname{head} F_i^{(t)}D
\cong \operatorname{soc} F_i^{(t)} D \cong \tilde f_i^t D$.
Similarly, for $0 \leq t \leq r$,
$\operatorname{head} E_i^{(t)}D
\cong \operatorname{soc} E_i^{(t)} D \cong \tilde e_i^t D$.
\item
The action of symmetric polynomials in the dots induces a surjective algebra homomorphism
$\kk[y_{n+1},\ldots,y_{n+t}]^{S_t}
\twoheadrightarrow
\End\bigl(F_i^{(t)}D\bigr)$
for $0\leq t\leq s$. Similarly for $E_i^{(t)}D$ when $0\leq t\leq r$.
\item
If $r=0$, then $E_i^{(t)}F_i^{(t)}D$ is a direct sum of copies of $D$ for any
$0\leq t\leq s$.
\end{enumerate}
\end{theorem}

\begin{proof}
The categorical action from \cref{SS:2-representation} is nilpotent because
the dots have positive degree and the cyclotomic KLR algebras
are finite dimensional. Hence, (1)--(3) 
follow from \cite[Th.~4.31]{brundanCategoricalActions2016}.
The direct sum assertion in (4) follows
by the argument of \cite[Lem.~4.14]{Rou2KM}.
\end{proof}

\medskip
\begin{center}
\fbox{
\begin{minipage}{0.57\textwidth}
For the remainder of the subsection,
we assume that $e \geq 3$.
\end{minipage}
}
\end{center}
\medskip

Fix neighbouring vertices $i,j\in I$.
Each connected component of the subcrystal of $B(\Lambda)$ generated by the Kashiwara operators of colours $i$ and $j$
is the crystal of a finite-dimensional irreducible $\sl_3$-module.
On each such component, let $\Lusz_{iji}$ and $\Lusz_{jij}$ be the
Lusztig parametrizations associated to the reduced words $iji$ and $jij$,
normalized so that the highest-weight vertex has coordinates $(0,0,0)$;
see \cite[Sec.~2, Sec.~8]{lusztigCanonicalBases1990}.
This defines two functions
$\Lusz_{jij}, \Lusz_{iji}\colon B(\Lambda) \to \N^3$
which are related by
\begin{equation}\label{eq:transition}
\Lusz_{iji}=T\circ\Lusz_{jij},
\end{equation}
where
$T(a,b,c)\coloneq\bigl(b+c-m,m,a+b-m\bigr)$
for $m\coloneq\min(a,c)$;
see \cite[Prop.~5.2(ii)]{kamnitzerMirkovicVilonenCycles2010}.
If $\Lusz_{iji}(D)=(a,b,c)$ then $\ep_i(D)=a$, and
\begin{align}
\Lusz_{iji}(\tilde e_iD)&=(a-1,b,c),&
\Lusz_{iji}(\tilde f_iD)&=(a+1,b,c)
\end{align}
whenever the corresponding operator is non-zero; see
\cite[Props.~1.19, 1.29]{tingleyMirkovicVilonenPolytopes2016}.
The analogous formulas for $\tilde e_j$ and $\tilde f_j$
are obtained by interchanging $i$ and $j$.

\begin{lemma}\label{lem:picanha}
Assume $e \geq 3$.
Let $i,j \in I$ be neighbours and let $D$ be an irreducible
$R_\beta^{\Lambda}$-module.
Assume that $\ep_j(D)=0$,
so $\Lusz_{jij}(D)=(0,b,c)$ for some $b,c\geq0$.
Set $r\coloneq\ep_i(D)$ and $t\coloneq\varphi_j(D)$. Then
\begin{align*}
\ep_i(F_j^{(t)}D)
&=\ep_j(E_i^{(r)}D)=r-t+\varphi_j(E_i^{(r)}D),\\
\varphi_i(F_j^{(t)}D)
&=\varphi_i(D)+\varphi_j(E_i^{(r)}D).
\end{align*}
\end{lemma}

The following picture illustrates the 
$\sl_3$ Mirkovi\'c--Vilonen polytopes
arising in the lemma:
\[\qquad\qquad\qquad\qquad
\begin{tikzpicture}[scale=0.55,x={(0.866cm,0.5cm)},y={(-0.866cm,0.5cm)},
baseline=(current bounding box.center),every node/.style={font=\scriptsize},
v/.style={circle,fill,inner sep=1.4pt}]
\draw[very thick] (0,0) -- node[below left,inner sep=1pt] {$\color{blue}b$} (0,2) -- node[above left,inner sep=1pt] {$\color{blue}r=b+c$} (3,2);
\draw[very thick] (0,0) -- node[below right,inner sep=1pt] {$\color{blue}c$} (1,0) -- node[right] {$\color{blue}b$} (3,2);
\foreach \x in {(0,0),(0,2),(3,2),(1,0)} \node[v] at \x {};
\node at (-0.8,-0.8) {\normalsize$D$};
\end{tikzpicture}
\qquad\xrightarrow{\ \textstyle\tilde f_j^{\,t}\ }\ 
\begin{tikzpicture}[scale=0.55,x={(0.866cm,0.5cm)},y={(-0.866cm,0.5cm)},
baseline=(current bounding box.center),every node/.style={font=\scriptsize},
v/.style={circle,fill,inner sep=1.4pt}]
\draw[very thick] (0,0) -- node[below left,inner sep=1pt] {$\color{blue}t+b-c$} (0,3) -- node[left] {$\color{blue}c$} (1,4) -- node[above left,inner sep=1pt] {$\color{blue}\ep_i(F_j^{(t)}D)=b$} (3,4);
\draw[very thick] (0,0) -- node[below right,inner sep=1pt] {$\color{blue}c$} (1,0) -- node[right] {$\color{blue}b$} (3,2) -- node[above right,inner sep=1pt] {$\color{blue}t$} (3,4);
\foreach \x in {(0,0),(0,3),(1,4),(3,4),(1,0),(3,2)} \node[v] at \x {};
\node at (-0.8,-0.8) {\normalsize$F_j^{(t)}D$};
\end{tikzpicture}
\qquad\qquad\qquad
\begin{tikzpicture}[scale=0.55,x={(0.866cm,0.5cm)},y={(-0.866cm,0.5cm)},
baseline=3mm,every node/.style={font=\scriptsize}]
\draw[gray,->,very thick] (0,0) -- (1.5,0) node[above right,inner sep=1pt] {$\color{gray}\al_i$};
\draw[gray,->,very thick] (0,0) -- (0,1.5) node[above left,inner sep=1pt] {$\color{gray}\al_j$};
\draw[gray,->,very thick] (0,0) -- (1.5,1.5) node[above] {$\color{gray}\al_i+\al_j$};
\end{tikzpicture}
\]

\begin{proof}
By \cref{thm:crystal}(1)--(2),
$E_i^{(r)}D\cong\tilde e_i^{\,r}D$ and
$F_j^{(t)}D\cong\tilde f_j^{\,t}D$.
By \cref{eq:transition}, we have that
\[
\Lusz_{iji}(D)=(b+c,0,b),
\]
so $r=b+c$ and $\Lusz_{iji}(E_i^{(r)}D)=(0,0,b)$.
Applying $T$ gives $\Lusz_{jij}(E_i^{(r)}D)=(b,0,0)$,
so $\ep_j(E_i^{(r)}D)=b$.
Since $h_j(\wt(D))=t$, we have that
$h_j(\wt(E_i^{(r)}D))=t-r$.
It follows from \cref{stargate} that
\[
\varphi_j(E_i^{(r)}D)=t-r+b=t-c.
\]
In particular, $t\geq c$. Therefore
$\Lusz_{jij}(F_j^{(t)}D)=(t,b,c)$
and 
$\Lusz_{iji}(F_j^{(t)}D)=(b,c,t+b-c)$.
So $\ep_i(F_j^{(t)}D)=b=r-t+\varphi_j(E_i^{(r)}D)$.
Finally,
\[
\varphi_i(F_j^{(t)}D)
=b+h_i(\wt(D))+t
=\varphi_i(D)+\varphi_j(E_i^{(r)}D).
\qedhere
\]
\end{proof}

\setcounter{section}{2}
\section{Self-extensions and splitting indices}
\label{sec:exts}

In this section, we first show that self-extensions with an odd grading shift split. Following \cite[Sec.~2]{boehmlerSelfextensionsSimple2026}, 
we then relate splitting under divided-power restriction to the action of the center, and deduce that a non-split self-extension has at most one splitting index.

\begin{lemma}\label{lem:parity}
For $\beta\in Q_+$ of height $n$, let $D$ be a finite-dimensional graded irreducible
$R_\beta^{\Lambda}$-module. Then
$\Ext^1(D,D)_{2d+1}=0$
for all $d \in \Z$.
\end{lemma}

\begin{proof}
For $\bi=i_1\cdots i_n\in I^\beta$, define
\[
\theta(\bi)\coloneq
\#\{(a,b)\mid 1\leq a<b\leq n,\ i_b=i_a+1\}.
\]
If $e\geq3$, interchanging two adjacent letters changes the parity
of $\theta(\bi)$ precisely when those letters are neighbouring vertices
of the Dynkin diagram.
If $e=2$, then $\theta(\bi)$ counts pairs of positions carrying distinct
labels and is therefore unchanged by permuting the letters, while every
homogeneous KLR generator has even degree.
In either case, the degrees of the KLR generators give
\begin{align*}
\deg(y_a e(\bi))&\equiv0\pmod2,&
\deg(\psi_a e(\bi))
&\equiv\theta(s_a(\bi))-\theta(\bi)\pmod2.
\end{align*}
It follows by multiplying generators that every homogeneous element
of $e(\bj)R_\beta^{\Lambda}e(\bi)$ has degree congruent to
$\theta(\bj)-\theta(\bi)$ modulo $2$.
Consequently, every graded $R_\beta^{\Lambda}$-module $V$ has a
decomposition into graded submodules
\begin{align*}
V&=V^{\overline0}\oplus V^{\overline1},
&
V^{\overline\epsilon}&\coloneq
\bigoplus_{\bi\in I^\beta}
\!\bigoplus_{\substack{k\in\Z\\
k-\theta(\bi)\equiv\epsilon\!\!\!\!\!\pmod2}}
e(\bi)V_k
\quad(\epsilon=0,1).
\end{align*}
Degree-preserving homomorphisms preserve this decomposition.
Since $D$ is graded irreducible, $D=D^{\overline\epsilon}$ for some
$\epsilon\in\{0,1\}$. An odd grading shift interchanges the two
summands, so
$(q^{2d+1}D)^{\overline\epsilon}=0$.
Now consider a short exact sequence
\[
0\longrightarrow q^{2d+1}D\longrightarrow V\longrightarrow D\longrightarrow0
\]
with degree-preserving maps. Taking the $\overline\epsilon$-summands
gives an isomorphism $V^{\overline\epsilon}\xrightarrow{\sim}D$.
Its inverse followed by the inclusion
$V^{\overline\epsilon}\hookrightarrow V$ is a degree-preserving splitting.
\end{proof}

Take $\beta=\sum_{i\in I}m_i\alpha_i\in Q_+$ of height $n$, and let $D$ be a graded irreducible $R_\beta^{\Lambda}$-module. By \cref{lem:parity}, it remains to consider self-extensions with an even grading shift. Fix $d\in\Z$ and a short exact sequence as in \cref{eq:extension}.
We do not yet impose the assumption that it is non-split.
Let $\nu \colon \selfext \to \selfext$ be the composite
$
\selfext \stackrel{\pi}{\twoheadrightarrow} D\stackrel{\id}{\longrightarrow} q^{2d}D \stackrel{\iota}{\hookrightarrow} \selfext$.
Thus, $\nu$ is non-zero and homogeneous of degree $2d$, and $\nu^2 = 0$.
Let $Z$ be the central subalgebra of $R_\beta^{\Lambda}$ generated by the elements $z_{i,k}$, and let $Z_{>0}$ be its ideal of elements of positive degree.  Every element of $Z_{>0}$ annihilates both $q^{2d}D$ and $D$, so its action on $\selfext$ factors through a homomorphism $D \to q^{2d}D$.  Since $D$ is absolutely irreducible, $\End(D) \cong \kk$, so this action is a scalar multiple of $\nu$.  For $1 \leq k \leq m_i$,
$z_{i,k}$ is homogeneous of positive degree $2 k$, so it acts by zero on $\selfext$ unless $k = d$.

\begin{definition}
For each $i \in I$, we define a scalar $c_i(\selfext) \in \kk$ as follows.  If $1 \leq d \leq m_i$, let $c_i(\selfext)$ be the unique scalar satisfying
$z_{i,d}\big|_\selfext = (-1)^d c_i(\selfext) \, \nu$.
In all other cases, set $c_i(\selfext) \coloneq 0$.
Equivalently,
\[
z_i(u)\big|_\selfext = u^{m_i} \, \id_\selfext + c_i(\selfext) \, u^{m_i-d} \nu.
\]
\end{definition}

If \cref{eq:extension} splits, then $Z_{>0}$ annihilates $\selfext$, so $c_i(\selfext) = 0$ for all $i \in I$.  Consequently, if $c_i(\selfext) \ne 0$ for some $i \in I$, then the extension is non-split.
\begin{center}
\fbox{
\begin{minipage}{0.65\textwidth}
For the remainder of the section, we assume that \cref{eq:extension} is non-split.
\end{minipage}
}
\end{center}

\begin{definition}
We say that $i \in I$ 
is a \emph{splitting index} for the extension \cref{eq:extension} if  $\ep_i(D)>0$ and the extension splits after applying the divided-power restriction functor $E_i^{(\ep_i(D))}$.
\end{definition}

The following proposition is the KLR analogue of \cite[Prop.~2.1]{boehmlerSelfextensionsSimple2026}.

\begin{proposition}\label{prop:splitting}
Let $i$ be a splitting index for the extension \cref{eq:extension}, and put $r\coloneq\ep_i(D)$ and $s\coloneq\varphi_i(D)$. Then $c_i(\selfext)\neq0$, $c_j(\selfext)=0$ for $j\neq i$, and $s>0$.
\end{proposition}

\begin{proof}
We work with the underlying ungraded modules.  Put $L \coloneq E_i^{(r)} D$ and $P \coloneq F_i^{(r)} L$.  Let $\pi \colon \selfext \twoheadrightarrow D$ be the quotient map in \cref{eq:extension}.  Since $i$ is a splitting index, $E_i^{(r)} \pi$ has a section.  By adjunction, this section corresponds to a map $f \colon P \to \selfext$ such that $\pi \circ f$ corresponds to $1_L$.  Thus $\pi \circ f$ is non-zero and hence surjective.  If the image of $f$ were proper, it would map isomorphically onto $D$, contradicting non-splitting.  Thus $f$ is surjective.

By \cref{thm:crystal}(1), $L$ is irreducible, $E_i L = 0$ and $\varphi_i(L) = r + s$.  If $s = 0$, then $P$ would be irreducible by the same result, a contradiction.
Since $L$ is irreducible, each $z_j(u)$ acts on $L$ by its leading term.  By \cref{lem:central-induction}, $z_j(u)$ therefore acts on $P$, and hence on $\selfext$, by $u^{m_j}$ for $j \ne i$, giving $c_j(\selfext) = 0$.  For the label $i$, the same lemma gives
\[
z_i(u)\big|_P = u^{m_i-r} \prod_{a=n-r+1}^n (u - y_a).
\]
Its coefficients therefore generate $\End(P)$ as an algebra
by \cref{thm:crystal}(3).

Since $E_i L = 0$, it follows from \cref{thm:crystal}(4) that $E_i^{(r)} P$ is a direct sum of copies of $L$.  Thus $E_i^{(r)} f$ is a split surjection.  Applying $\Hom(L,-)$ and using adjunction gives a surjection
\begin{align*}
\End(P) &\rightarrow \Hom(P,\selfext),&g &\mapsto f \circ g.
\end{align*}
The codomain here has dimension two, since $L$ is absolutely irreducible and
\[
\Hom(P,\selfext) \cong \Hom(L,E_i^{(r)} \selfext) \cong \Hom(L,L \oplus L).
\]
If $c_i(\selfext) = 0$, all coefficients of $z_i(u)$ would act by scalars on $\selfext$.  Since $f$ intertwines their actions on $P$ and $\selfext$, every composite $f \circ g$ with $g \in \End(P)$ would then lie in $\kk f$, a contradiction.
\end{proof}

For symmetric groups in odd characteristic, the uniqueness assertion in the following corollary is  implicit in the proofs of \cite[Lem.~4.1, Th.~4.3]{morottiSelfextensionsIrreducible2025}.

\begin{corollary}\label{cor:unique-splitting}
A non-split self-extension has at most one splitting index.
\end{corollary}

\setcounter{section}{3}
\section{Proof of the Main Theorem}
\label{sec:proofs}

The preceding section relates splitting indices to the scalars $c_i(\selfext)$.  We now compute how these scalars change under reflection and use this calculation to complete the proof of the \cref{thm:main}.

Let $D$ be a graded irreducible $R_\beta^{\Lambda}$-module with $\ep_j(D)=0$, and put $t\coloneq\varphi_j(D)$. By \cref{thm:crystal}(1), the module $D'\coloneq F_j^{(t)}D$ is irreducible and represents, up to grading shift, the opposite end of the $j$-string.  Following \cite[Sec.~2.5]{geraniosSelfextensionsIrreducible2022}, we call $D'$ the \emph{$j$-reflection} of $D$. If $\lambda=\wt(D)$, then $t=h_j(\lambda)$ and
\begin{align*}
\wt(D')&=\lambda-t\alpha_j=s_j(\lambda),&
s_j(\lambda)\coloneq\lambda-h_j(\lambda)\alpha_j,
\end{align*}
where $s_j$ is the simple Weyl group reflection. By \cref{eq:defect-ends}, the two ends of the $j$-string have the same defect, while passing from an interior vertex to either end strictly decreases the defect. For a self-extension of $D$ of the form \cref{eq:extension}, we refer to the extension obtained from it by applying
the exact functor $F_j^{(t)}$ as the \emph{reflected extension}.

After forgetting the grading, $F_j^{(t)}$ induces an isomorphism
$\Ext^1(D,D)\cong\Ext^1(D',D')$,
as in \cite[Lem.~2.22]{geraniosSelfextensionsIrreducible2022} for symmetric groups. This follows from exact adjunction, since the adjunction unit $D\to E_j^{(t)}D'$ is a non-zero map between irreducible modules by \cref{thm:crystal}(1), and hence an isomorphism.

\subsection{Central polynomials under divided-power induction}
\label{sec:bubbles}

For $j\in I$, the bubble generating function $\proofbubble{j}$ defined in \cref{bubblegeneratingfunction1} acts on $R_\beta^{\Lambda}\mmod$ by a formal Laurent series with coefficients in the center of $R_\beta^{\Lambda}$. For an $R_\beta^{\Lambda}$-module $V$, we write $\proofbubble{j}\big|_V$ for its action on $V$.

\begin{lemma}\label{lem:truncation}
Let $\beta\in Q_+$ have height $n$, and let $V\ne0$ be an $R_\beta^{\Lambda}$-module with $E_jV=0$.
\begin{enumerate}
\item 
The series $f(u) = \proofbubble{j}\big|_V$ is a monic polynomial of degree $h_j(\Lambda-\beta)$.
\item 
The element $f(y_{n+1})$ acts by zero on $F_j V$.
\end{enumerate}
\end{lemma}

\begin{proof}
In (2), the coefficients of $f(u)$ act on the second tensor factor of $F_j V$, while $y_{n+1}$ acts on the first tensor factor.  These actions commute, so the evaluation $f(y_{n+1})$ is well defined.
Since $E_j V = 0$, the constant polynomial $1$ annihilates the dot on $E_j V$.  Applying \cite[Lem.~5.1(1)]{brundanHeisenbergKacMoody2020} with this polynomial gives both assertions.
\end{proof}

The following formula for the action of the bubble generating function plays the role of the Jucys--Murphy identity in \cite[Lem.~3.1]{boehmlerSelfextensionsSimple2026}.

\begin{lemma}\label{lem:bubble}
On $R_{\beta}^{\Lambda}$-modules, $\proofbubble{j}$ acts by
$u^{h_j(\Lambda)} \prod_{i \in I} z_i(u)^{-a_{j,i}}$,
where negative powers of the monic polynomials $z_i(u)$ should be expanded as formal series in $u^{-1}$.
\end{lemma}

\begin{proof}
To determine the central series by which $\proofbubble{j}$ acts, it suffices to compute its value on $1 = \sum_{\bi \in I^\beta} e(\bi)$ in the regular module $R_{\beta}^{\Lambda}$.  Fix $\bi = (i_1,\dotsc,i_n) \in I^\beta$ and recall that
\[
R_{\beta}^{\Lambda} e(\bi) \cong F_{i_n} \dotsm F_{i_1} \kk,
\]
where $\kk$ is the regular $R_{0}^{\Lambda}$-module.
Using the downward bubble slide relation in \cref{bubslide}, we slide the bubble across all $n$ strings, into the region labelled $\Lambda$:
\[
\begin{tikzpicture}[KM,centerzero]
\proofacwgen{-1.8,0}{j}
\draw[to-] (-0.8,-0.4) \botlabel{i_n} -- (-0.8,0.4);
\node at (-0.4,0) {$\cdots$};
\draw[to-] (0,-0.4) \botlabel{i_1} -- (0,0.4);
\region{0.3,0}{\Lambda};
\end{tikzpicture}
=
\begin{tikzpicture}[KM,centerzero]
\draw[to-] (0,-0.4) \botlabel{i_n} -- (0,0.4);
\pin{0,0}{-1.2,0}{(u-x)^{-a_{j,i_n}}};
\node at (0.55,0) {$\cdots$};
\draw[to-] (3.2,-0.4) \botlabel{i_1} -- (3.2,0.4);
\pin{3.2,0}{2,0}{(u-x)^{-a_{j,i_1}}};
\proofacwgen{3.85,0}{j}
\region{4.95,0}{\Lambda};
\end{tikzpicture}\ .
\]
Since $R_0^\Lambda=\kk$ is concentrated in degree zero, the bubble generating function acts on $\kk$ by its leading term $u^{h_j(\Lambda)}$. By the preceding diagram, $\proofbubble{j}$ sends $e(\bi)$ to
\[
u^{h_j(\Lambda)} \left( \prod_{a=1}^n (u - y_a)^{-a_{j,i_a}} \right) e(\bi)
= u^{h_j(\Lambda)} \left( \prod_{i \in I} z_i(u)^{-a_{j,i}} \right) e(\bi),
\]
where the equality follows by grouping the factors according to their string labels and using the definition of $z_i(u)$.  Summing over $\bi \in I^\beta$ gives the claimed formula.
\end{proof}

For $V$ as in \cref{lem:truncation}, set $t = h_j(\Lambda-\beta)$ and let $f(u)$ be the bubble polynomial defined there.
We next show that the additional factor $\prod_{a=1}^t (u-y_{n+a})$ in \cref{lem:central-induction} equals $F_j^{(t)}(f(u))$.
For this, we first establish an identity in a deformed cyclotomic nil-Hecke algebra.
Let $Z$ be a commutative $\kk$-algebra and let $f(u) \in Z[u]$ be a monic polynomial of degree $t \geq 1$.  The \emph{deformed cyclotomic quotient} of the nil-Hecke algebra $\NH_t$ associated to $f(u)$ is
\[
\NH_t^f = (\NH_t\otimes_\kk Z)/J,
\]
where $J$ is the two-sided ideal generated by $f(y_1)$.

\begin{lemma}\label{lem:nilhecke}
In $\NH_t^f[u]$, we have that
$\displaystyle\prod_{a=1}^t (u - y_a) = f(u)$.
\end{lemma}

\begin{proof}
For $1 \leq a < t$, conjugation by the involution $s_a = \psi_a y_a - y_a \psi_a$ interchanges $y_a$ and $y_{a+1}$ and fixes the remaining dots.  Thus, if $g \in Z[y_1,\dotsc,y_t]$ belongs to $J$, then so does $s_a(g) = s_a g s_a$, and hence so does the divided difference
\[
\partial_a(g) = \frac{g - s_a(g)}{y_a - y_{a+1}}
= \psi_a g - s_a(g) \psi_a.
\]
Set $f_0(u) = f(u)$ and, for $1 \leq a \leq t$, define
\[
f_a(u) = \frac{f_{a-1}(u) - f_{a-1}(y_a)}{u - y_a}.
\]
Then $f_a(u)$ is monic of degree $t - a$ with coefficients in $Z[y_1,\dotsc,y_a]$.  We have that $f_0(y_1) \in J$, and
$f_a(y_{a+1}) = \partial_a \big( f_{a-1}(y_a) \big)$ for $1 \leq a < t$
since $s_a$ fixes the coefficients of $f_{a-1}(u)$.  Thus, $f_{a-1}(y_a) \in J$ for $1 \leq a \leq t$.  In $\NH_t^f[u]$ we therefore have $f_{a-1}(u) = (u - y_a) f_a(u)$ for each $a$.  Iterating and using $f_t(u) = 1$ proves the result.
\end{proof}

\begin{corollary}\label{cor:new-dots}
Let $\beta\in Q_+$ have height $n$, and let $V\ne0$ be an $R_\beta^{\Lambda}$-module with $E_jV=0$.  Set $\lambda \coloneq \Lambda - \beta$ and $t \coloneq h_j(\lambda)$.  Then, on $F_j^{(t)} V$, we have that
\[
\begin{tikzpicture}[KM,centerzero]
\draw[to-] (-2.4,-0.4) \botlabel{j} -- (-2.4,0.4);
\pin{-2.4,0}{-1.5,0}{u-x};
\node at (-0.65,0) {$\cdots$};
\draw[to-] (0,-0.4) \botlabel{j} -- (0,0.4);
\pin{0,0}{0.9,0}{u-x};
\region{1.6,0}{\lambda};
\end{tikzpicture}
=
\begin{tikzpicture}[KM,centerzero]
\draw[to-] (-1,-0.4) \botlabel{j} -- (-1,0.4);
\node at (-0.5,0) {$\cdots$};
\draw[to-] (0,-0.4) \botlabel{j} -- (0,0.4);
\proofacwgen{0.45,0}{j}
\region{1.5,0}{\lambda};
\end{tikzpicture}\ ,
\]
where there are $t$ strings on each side.  Equivalently, setting $f(u) \coloneq \proofbubble{j}\big|_V$, we have that
\[
\prod_{a=1}^t (u - y_{n+a})\Big|_{F_j^{(t)} V}
= F_j^{(t)} \big( f(u) \big)
\]
in $\End(F_j^{(t)} V)[u]$.
\end{corollary}

\begin{proof}
By \cref{lem:truncation}(1), $f(u)$ is a monic polynomial of degree $t$.  If $t = 0$, then $f(u) = 1$ and the result follows immediately.  Thus we may assume that $t \geq 1$.

By \cref{lem:truncation}(2), $f(y_{n+1})$ acts by zero on $F_j V$.  Applying $F_j^{t-1}$, we deduce that $f(y_{n+1})$ acts by zero on $F_j^t V$.
The coefficients of $f(u)$ act on the second tensor factor of $F_j^t V$, while $\NH_t$ acts on the first tensor factor.  Hence these actions commute.
Let $Z$ be the commutative $\kk$-subalgebra of $\End(V)$ generated by the coefficients of $f(u)$.  Since $f(y_1) \in \NH_t\otimes_\kk Z$ acts on $F_j^t V$ as $f(y_{n+1})$, which is zero, the action of $\NH_t\otimes_\kk Z$ factors through $\NH_t^f$.  Thus, by \cref{lem:nilhecke}, we have that
\[
\prod_{a=1}^t (u - y_{n+a}) = F_j^t \big( f(u) \big)
\]
in $\End(F_j^t V)[u]$.
Both sides commute with the nil-Hecke idempotent defining $F_j^{(t)} V$, since the left-hand side is symmetric in the new dots. Restricting to this summand proves the corollary.
\end{proof}

\subsection{The reflection argument}\label{sec:reflection}
The next proposition is the KLR analogue of \cite[Prop.~3.2]{boehmlerSelfextensionsSimple2026}.

\begin{center}
\fbox{
\begin{minipage}{0.9\textwidth}
For the remainder of the article, we assume that $e \geq 3$.
Write $\beta = \sum_{i \in I} m_i \alpha_i$ and $n=\height(\beta)$.
\end{minipage}
}
\end{center}

\begin{proposition}\label{prop:neighbour}
Let $D$ be a graded irreducible $R_{\beta}^{\Lambda}$-module and let $\selfext$ be a graded self-extension of $D$ of the form \cref{eq:extension}.  Suppose for some $i \in I$ that $c_i(\selfext) \ne 0$ and $c_k(\selfext) = 0$ for all $k \ne i$.
Let $j$ be a neighbour of $i$ such that $\ep_j(D) = 0$, and set $t \coloneq \varphi_j(D)$. Then $0<d \leq t$. Moreover, $\selfext' = F_j^{(t)} \selfext$ is a self-extension of the irreducible module $F_j^{(t)} D$,
$c_j(\selfext') = c_i(\selfext)$,
and $c_k(\selfext') = c_k(\selfext)$
for all $k \ne j$.
\end{proposition}

\begin{proof}
Since $\ep_j(D) = 0$, we have that $t = h_j(\Lambda - \beta)$.  Let $\nu$ be the endomorphism of $\selfext$ defined in \cref{sec:exts}.  Since $c_k(\selfext) = 0$ for all $k \ne i$, we have that $z_k(u)\big|_\selfext = u^{m_k} \, \id_\selfext$ for all such $k$.  Thus, by \cref{lem:bubble} and the fact that $a_{j,i} = -1$, we obtain
\[
\proofbubble{j}\big|_\selfext
= u^{t - m_i} z_i(u)\big|_\selfext
= u^t \, \id_\selfext + c_i(\selfext) \, u^{t-d} \nu.
\]
Since $E_j D = 0$ and $E_j$ is exact, we have that $E_j \selfext = 0$.  Hence the left-hand side is a polynomial in $u$ by \cref{lem:truncation}(1).  Since $c_i(\selfext) \nu \ne 0$, it follows that $d \leq t$.  Also, $d>0$ since $c_i(\selfext)\ne0$.

By \cref{thm:crystal}(1), the module $D' \coloneq F_j^{(t)} D$ is irreducible.  The functor $F_j^{(t)}$ is exact and commutes with grading shifts, so applying it to \cref{eq:extension} yields
\[
0 \longrightarrow q^{2d} D' \longrightarrow \selfext' \longrightarrow D' \longrightarrow 0.
\]
The corresponding non-zero endomorphism of $\selfext'$ is $\nu' \coloneq F_j^{(t)}(\nu)$. Applying \cref{cor:new-dots} to $\selfext$, we obtain
\[
\prod_{a=1}^t (u - y_{n+a})\Big|_{\selfext'}
= u^t \, \id_{\selfext'} + c_i(\selfext) \, u^{t-d} \nu'
\]
in $\End(\selfext')[u]$.
Since $c_j(\selfext) = 0$, we have that $z_j(u)\big|_\selfext = u^{m_j} \, \id_\selfext$.  Hence, \cref{lem:central-induction} gives
\[
z_j(u)\big|_{\selfext'}
= u^{m_j} \big( u^t \, \id_{\selfext'} + c_i(\selfext) \, u^{t-d} \nu' \big),
\]
so $c_j(\selfext') = c_i(\selfext)$.  For $k \ne j$, \cref{lem:central-induction} gives
$z_k(u)\big|_{\selfext'} = F_j^{(t)}\big(z_k(u)\big|_\selfext\big)$.
Consequently, $c_k(\selfext') = c_k(\selfext)$, since $F_j^{(t)}(\nu) = \nu'$.
\end{proof}

\begin{proof}[Proof of the \cref{thm:main}]
Suppose, for a contradiction, that the \cref{thm:main} fails.  Then, by \cref{lem:parity}, for some $\beta$, there exists a graded irreducible $R_{\beta}^{\Lambda}$-module $D$ admitting a non-split self-extension $\selfext$ of the form \cref{eq:extension}.  Among all such extensions, choose one for which the pair $(\defect(\beta),n)$ is lexicographically minimal, where $n$ is the height of $\beta$. Such a choice is possible since both $\defect(\beta)$ and $n$ are non-negative integers whenever $R_{\beta}^{\Lambda} \ne 0$.  
Since $R_{0}^{\Lambda} = \kk$, we have  that $\beta \ne 0$.

We first show that every index $i \in I$ with $\ep_i(D) > 0$ is a splitting index for the extension \cref{eq:extension}.  To this end, fix such an $i$ and put $r \coloneq \ep_i(D)$ and $s \coloneq \varphi_i(D)$.  By \cref{thm:crystal}(1), $E_i^{(r)} D$ is an irreducible $R_{\beta - r \al_i}^{\Lambda}$-module.  By \cref{eq:defect-ends}, the defect of $\beta - r \al_i$ is at most that of $\beta$, while its height is strictly smaller since $r > 0$.  By minimality, the short exact sequence obtained by applying $E_i^{(r)}$ to \cref{eq:extension} splits.  Thus $i$ is a splitting index.

Since $n > 0$, the idempotents $e(\beta - \al_{i},i)$ for $i \in I$ with $m_{i} > 0$ sum to $1$.  Thus $\ep_{i}(D) > 0$ for some $i \in I$.  By the preceding paragraph and \cref{cor:unique-splitting}, there is a unique index $i \in I$ with $\ep_i(D) > 0$.  For this index, put $r \coloneq \ep_i(D)$ and $s \coloneq \varphi_i(D)$.  By \cref{prop:splitting}, $c_j(\selfext) = 0$ for $j \ne i$, $c_i(\selfext) \ne 0$, and $s \geq 1$.

Consider the irreducible $R^{\Lambda}_{\beta-r\al_i}$-module $L \coloneq E_i^{(r)} D$.  If $\beta=r\al_i$, then $h_i(\Lambda) = r+s \geq 2$, contradicting our hypotheses.  Thus $\beta-r\al_i\neq 0$. Since $E_i L=0$ by \cref{thm:crystal}(1), there is an index $j\neq i$ with $\ep_j(L) > 0$.  Moreover, $j$ is a neighbour of $i$, since otherwise $E_j L \cong E_i^{(r)} E_j D = 0$.  Set $t \coloneq \varphi_j(D)$.

Since $\ep_j(D) = 0$, it follows from \cref{prop:neighbour} that $t > 0$ and that $\selfext' = F_j^{(t)} \selfext$ is a self-extension of the irreducible module $D' \coloneq F_j^{(t)} D$ with $c_i(\selfext') = c_j(\selfext') = c_i(\selfext) \ne 0$.  In particular, the reflected extension is non-split.  By \cref{eq:defect-ends}, $\defect(\beta + t \al_j) = \defect(\beta)$.

Set $r' \coloneq \ep_i(D')$ and $s' \coloneq \varphi_i(D')$.  By \cref{lem:picanha}, we have that
$r' = \ep_j(L) > 0$
and $s' \geq s \geq 1$.
Since $c_j(\selfext') \ne 0$ and $j \ne i$, it follows from \cref{prop:splitting} that $i$ is not a splitting index for the reflected extension.  Hence $E_i^{(r')} \selfext'$ is a non-split self-extension of the irreducible module $E_i^{(r')} D'$.  By \cref{eq:defect-ends}, we have that
\[
\defect(\beta + t \al_j - r' \al_i)
= \defect(\beta) - r' s'
< \defect(\beta).
\]
This contradicts minimality.
\end{proof}

\begin{remark}\label{rem:GKM}
For symmetric groups in odd characteristic, the reflection followed by restriction in the above proof parallels the case of a single reflection in Trick~2 of \cite[Sec.~7.1]{geraniosSelfextensionsIrreducible2022}.
There, an additional combinatorial condition on the reflected partition ensures that restriction preserves non-split self-extensions.
The argument using central elements in \cite{boehmlerSelfextensionsSimple2026} removes the need for this condition.
\end{remark}

\printbibliography

\end{document}